\documentclass[11pt,a4paper]{article}
\usepackage[T1]{fontenc}
\usepackage[utf8]{inputenc}
\usepackage{lmodern,microtype}
\usepackage[margin=27mm]{geometry}
\usepackage{amsmath,amssymb,amsthm,mathtools}
\usepackage[hidelinks]{hyperref}
\usepackage{color}
\usepackage{tikz}
\newif\ifReviewMarkup
\ReviewMarkuptrue
\definecolor{AuditBlue}{RGB}{0,55,160}
\definecolor{AuditOrange}{RGB}{175,75,0}

\hypersetup{pdftitle={Stability of measurable equilibria for compressible two-fluid systems},
 pdfauthor={Alexis F. Vasseur and Ewelina Zatorska}}
\numberwithin{equation}{section}
\newtheorem{theorem}{Theorem}
\newtheorem{lemma}{Lemma}[section]
\theoremstyle{definition}
\newtheorem{definition}{Definition}[section]
\newtheorem{proposition}[lemma]{Proposition}
\theoremstyle{remark}
\newtheorem{remark}[lemma]{Remark}
\newcommand{\Om}{\Omega}
\newcommand{\QT}{Q_T}
\newcommand{\dd}{\,\mathrm d}
\newcommand{\R}{\mathbb R}
\newcommand{\diver}{\operatorname{div}}
\newcommand{\esssup}{\operatorname*{ess\,sup}}

\newcommand{\U}{\mathcal U}
\renewcommand{\H}{\mathcal H}
\newcommand{\G}{\mathcal G}
\newcommand{\J}{\mathcal J}
\newcommand{\F}{\mathcal F}
\newcommand{\E}{\mathcal E}
\newcommand{\Diss}{\mathcal D}
\newcommand{\X}{\mathcal X}
\newcommand{\C}{\mathcal C}
\newcommand{\Sstress}{\mathbb S}
\newcommand{\qbar}{\bar q}
\newcommand{\qe}{q_{\rm e}}
\newcommand{\qa}{q_{\rm a}}

\newcommand{\norm}[1]{\left\lVert#1\right\rVert}
\title{Stability of measurable equilibria 
for compressible two-fluid systems}
\author{Alexis F. Vasseur\thanks{Department of Mathematics,
The University of Texas at Austin, 2515 Speedway, Stop C1200,
Austin, TX 78712, USA.
Email: \href{mailto:vasseur@math.utexas.edu}{\texttt{vasseur@math.utexas.edu}}.}
\and Ewelina Zatorska\thanks{Mathematics Institute,
University of Warwick, Zeeman Building, Coventry CV4 7AL,
United Kingdom.
Email: \href{mailto:Ewelina.Zatorska@warwick.ac.uk}{\texttt{Ewelina.Zatorska@warwick.ac.uk}}.}}
\date{}

\begin{document}
\maketitle

\begin{abstract}
We prove stability of stationary configurations of two compressible, viscous fluids sharing a common velocity in three space dimensions. At equilibrium, the mixture is at rest and its pressure is constant, but the proportions of the two fluids may vary arbitrarily in space. We allow measurable density profiles, including discontinuities and regions occupied by only one fluid. We consider both the explicit pressure law \(p(\rho,n)=\rho^\gamma+n^\Gamma\) and the algebraic closure imposing equal phase pressures, for independent exponents \(\gamma,\Gamma\ge9/5\). Within the finite-energy weak-solution class constructed by Wen, we show that, as the initial relative-energy distance from a prescribed equilibrium tends to zero, both densities converge strongly to that equilibrium on every fixed finite time interval. 
The proof uses a comparison state whose composition is transported by the fluid velocity while its pressure remains fixed. Conservation of the partial masses weighted by functions of the transported composition yields a relative-energy estimate without differentiating the equilibrium profile. For the explicit pressure, the physical relative energy controls both densities. For the algebraic closure, an additional conserved quantity distinguishes different compositions at the same pressure. These estimates allow us to pass from comparison with the transported state to stability of the original stationary profile.
\end{abstract}



\section{Introduction}
Two-fluid models describe mixtures in which different constituents occupy
fractions of the same macroscopic volume. In an averaged description,
small-scale interfaces are replaced by partial densities and volume
fractions, while closure assumptions specify the phase pressures and
interactions. Depending on the regime, the phases may have separate
velocities or share a common one; see Bresch--Desjardins--Ghidaglia--Grenier--Hillairet~\cite{BDGGH18}.
We consider the viscous common-velocity system in a bounded
three-dimensional domain with no-slip boundary conditions, with two
continuity equations and one momentum equation for the mixture. There is no mass
transfer, external forcing or surface tension. We treat the additive
pressure $p_{\rm e}(\rho,n)=\rho^\gamma+n^\Gamma$ as well as the algebraic pressure closure
that imposes equal intrinsic phase pressures. In the latter case,
$\rho=\alpha\rho_+$ and $n=(1-\alpha)\rho_-$: the conserved partial
densities differ from the intrinsic phase densities entering the pressure
law. The two closures have different energy structures despite the common
form of the balance equations.

The absence of composition diffusion leaves a large family of equilibria:
any state at rest with constant positive pressure is stationary, even when
its composition varies discontinuously in space. We ask whether a weak
solution starting close to a prescribed member of this family remains
close on a fixed finite time interval. Our result allows arbitrary
measurable reference profiles, including pure-phase regions. The issue is
therefore not stability of a smooth equilibrium alone, but stability of a
possibly irregular distribution of the two phases.

The weak existence theory must control two transported densities and
identify their nonlinear pressure under weak convergence.
Vasseur--Wen--Yu~\cite{VWY} developed a variable-reduction argument for the
additive pressure. For the algebraic closure,
Bresch--Mucha--Zatorska~\cite{BMZ19} constructed global finite-energy
solutions in the semi-stationary Stokes regime, using a compactness method
adapted to the implicit pressure. Novotn\'y--Pokorn\'y~\cite{NP} treated
models including the full momentum equation. Wen~\cite{Wen} established
global finite-energy weak solutions for both laws considered here, with
independent exponents $\gamma,\Gamma\ge9/5$ and without requiring one
partial density to dominate the other. This last feature permits the
pure-phase reference states central to our result. As Wen also notes, related transport structures occur in fluid--particle
limits and compressible Oldroyd--B models. 
In reduced non-resistive magnetohydrodynamics, density and a scalar
magnetic field satisfy continuity equations with the same velocity,
while the momentum equation uses the fluid density as its inertial
density. See Li--Sun~\cite{LS19} and
Fanelli--Kwon--Wr\'oblewska-Kami\'nska~\cite{FKW25}.

Relative entropy, originating in the work of
Dafermos~\cite{Dafermos79} and DiPerna~\cite{DiPerna79}, provides a natural
framework for stability and weak--strong uniqueness. For a one-velocity
Baer--Nunziato-type model, Jin--Novotn\'y~\cite{JN19} established a relative-energy
inequality and weak--strong uniqueness. Additive pressures are also
covered by the dissipative-solution theories of
Jin--Kwon--Ne\v casov\'a--Novotn\'y~\cite{JKNN21} and
Li--She~\cite{LiShe22}; the latter uses weak--strong uniqueness to prove
convergence of finite-volume approximations to a strong solution.
For the algebraic closure, Li--Zatorska~\cite{LZ21} proved
conditional weak--strong uniqueness for weak solutions with bounded
densities. Li--Luk\'a\v cov\'a-Medvid'ov\'a--Pokorn\'y--Zatorska~\cite{LLMPZ}
established weak--strong uniqueness through relative entropy estimates
that also control composition.
Related
relative-energy uniqueness results hold for compressible diffuse-interface
models~\cite{FPP19}. The method also enters singular-limit problems,
including Lebot's low-Mach analysis of the algebraic closure~\cite{Lebot26}.
These results motivate our comparison, but their regular reference
solutions cannot be replaced directly by an arbitrary measurable steady
state.

The extension of relative entropy to discontinuous comparisons was
developed by L\'eger--Vasseur~\cite{LV11} and through the
$a$-contraction method of Vasseur~\cite{V16} and Kang--Vasseur~\cite{KV16},
which combines weighted relative entropies with a shift of the wave.
Vasseur--Wang~\cite{VW15} studied a zero-heat-conductivity limit to a
one-dimensional contact, while Kang--Vasseur--Wang~\cite{KVW} treated a
planar three-dimensional Euler contact without shear selected by
zero-dissipation limits. Kang--Vasseur--Wang~\cite{KVW25} also used
$a$-contraction with shifts to prove time-asymptotic stability, under
small regular perturbations, of small-amplitude one-dimensional
shock--contact--rarefaction patterns for Navier--Stokes--Fourier.

A closely related recent result is due to
Faile--Lacroix-Violet--Vasseur~\cite{FLV26}. They established stability
and uniqueness of general constant-pressure entropy waves of the
three-dimensional Euler system within a class of vanishing-dissipation
limits from Navier--Stokes--Fourier. Their proof transports a spatially
irregular reference profile and reconstructs its density at fixed
pressure. The present paper treats a viscous two-fluid system with fixed
viscosity. It allows pure-phase reference regions and proves strong
convergence of both partial densities at their energy exponents on each
fixed finite time interval. We transport the reference mass fraction and
use the resulting relative-energy estimate to recover the prescribed
measurable equilibrium.

The transport argument also relates to a very recent work of  Burtea and Zatorska~\cite{BZjoint} on segregated data with an increasingly fine phase partition. They identify a
weak limit governed by a one-velocity Baer--Nunziato system, in which
the difference of the phase pressures drives the volume fraction. Here
the equilibrium composition is fixed along the sequence, and small
initial relative energy yields strong convergence to that composition.
The common analytical ingredient of these works is joint renormalisation of a bounded
fraction and a partial density. In Lemma~\ref{lem:transport} it yields
the conservation law for a partial density weighted by a continuous
function of the transported equilibrium label.

\subsection{Setting of the system}\label{sec:main}
Let $\Om\subset\R^3$ be a bounded domain of class $C^{2+\nu}$,
$\nu>0$, and fix $T<\infty$. We write
\[
 q=(\rho,n),\qquad m=\rho+n,\qquad
 \C=[0,\infty)^2,\qquad \QT=(0,T)\times\Om.
\]
The equations are
\begin{equation}\label{system}
 \begin{aligned}
 \partial_t\rho+\diver(\rho u)&=0,\\
 \partial_t n+\diver(nu)&=0,\\
 \partial_t(mu)+\diver(mu\otimes u)+\nabla p(q)
 &=\diver\Sstress(\nabla u),
 \end{aligned}
\end{equation}
with the initial and boundary data
\begin{equation}\label{boundary-data}
\begin{aligned}
 &u|_{\partial\Om}=0 \quad\text{on }(0,T)\times\partial\Om,\\
 &(\rho,n,mu)|_{t=0}=(\rho_0,n_0,M_0)\quad\text{in }\Om .
\end{aligned}
\end{equation}

In the system above the unknowns $\rho$, $n$  and $u$ represent the densities of two fluids and their joint velocity.

The Newtonian viscous stress is:
\begin{equation}\label{stress}
 \Sstress(\nabla u)=\mu(\nabla u+\nabla u^{\mathsf T})
       +\lambda(\diver u)I,
 \qquad \mu>0,\quad 2\mu+3\lambda\ge0.
\end{equation}

We consider two constitutive laws for $p$.
\paragraph{Explicit additive pressure.}
\begin{equation}\label{explicit}
 p_{\rm e}(q)=\rho^\gamma+n^\Gamma,
\end{equation}
with constants $\gamma,\Gamma>1$.
The corresponding internal energy is then
\begin{equation}\label{explicitH}
\H(q)=\frac{\rho^\gamma}{\gamma-1}
                    +\frac{n^\Gamma}{\Gamma-1}.
\end{equation}

\paragraph{Algebraic pressure closure.}
\begin{equation}\label{closure}
p_{\rm a}(q)= A_+\rho_+^\gamma=A_-\rho_-^\Gamma,
 \qquad \rho\rho_-+n\rho_+=\rho_+\rho_-,
\end{equation}
with constants $A_+,A_->0$ and $\gamma,\Gamma>1$.
In this definition $\rho_+=\rho_+(\rho,n)$ and $\rho_-=\rho_-(\rho,n)$ represent the densities of fluids $+$ and $-$ and are given implicitly in terms of $\rho,n$.
 One can also construct  $\alpha=\alpha(\rho,n)\in [0,1]$, corresponding to a volume fraction of fluid $+$, such that
\begin{equation}\label{closure0}
 \rho=\alpha\rho_+,\qquad n=(1-\alpha)\rho_-.
\end{equation}
In the case of algebraic pressure, the corresponding internal energy is given by
\begin{equation}\label{potentials}
    \U(q)=\alpha H_+(\rho_+)+(1-\alpha)H_-(\rho_-),
\end{equation}
where
\begin{equation}\label{potentials0}
    H_+(z)=\frac{A_+z^\gamma}{\gamma-1},\quad 
 H_-(z)=\frac{A_-z^\Gamma}{\Gamma-1}.
\end{equation}

At total vacuum we set $p_{\rm a}(0)=\U(0)=0$.
On the vacuum set the volume fraction may take any measurable value
in $[0,1]$.

\subsection{Main result and proof strategy}

Let us first fix one of the two pressure laws $p_i$, $i\in\{{\rm e},{\rm a}\}$, and a
measurable equilibrium $\bar q(x)=(\bar\rho(x),\bar n(x))$ at pressure
$p_0>0$. This means that $p_i(\bar q)=p_0$.
Our two stability Theorems~\ref{thm:explicit} and~\ref{thm:algebraic} concern stability with respect to such prescribed profiles. On every fixed
interval $(0,T)$, vanishing initial relative energy implies convergence
of the two partial densities to $\bar\rho$ and $\bar n$ in
$L^\infty(0,T;L^\gamma(\Om))$ and $L^\infty(0,T;L^\Gamma(\Om))$,
respectively. For the algebraic closure we also obtain convergence of
the volume fraction in $L^\infty(0,T;L^r(\Om))$ for every finite $r\ge1$.

The proof of these theorems relies on a relative energy method extended to work for any measurable reference state. In order to understand the construction of the reference state, let us first discuss parametrization of equilibrium corresponding to a fixed pressure $p_0$.

Suppose we already know the equilibrium $(\bar\rho,\bar n)$. At a point $x$, function
$\bar Y(x)=\bar\rho(x)/\bar m(x)$ where
$\bar m(x)=\bar\rho(x)+\bar n(x)>0$ describes fraction of the total mass that the first fluid accounts for. Clearly, we have $\bar Y(x)\in[0,1]$, and the two partial densities are given as $\bar\rho(x)=\bar m(x)\bar Y(x)$ and $\bar n(x)=\bar m(x)(1-\bar Y(x))$. 

Conversely, suppose we know only the pressure $p_0$ and a mass fraction $s\in[0,1]$.
A pair with that fraction must have the form $(Ms,M(1-s))$.
The pressure condition determines the unique total density $M=m_i(s)$.
We denote the resulting pair by $q_i(s)$, so that

\[
 p_i\bigl(m_i(s)s,m_i(s)(1-s)\bigr)=p_0,\qquad
 q_i(s)=m_i(s)(s,1-s).
\]

Now take $s=\bar Y(x)$. The prescribed total density $\bar m(x)$
already satisfies this pressure condition, since
$p_i(\bar\rho(x),\bar n(x))=p_0$. Uniqueness therefore gives, for
almost every $x$,

\[
 m_i(\bar Y(x))=\bar m(x),\qquad
 q_i(\bar Y(x))
 =\bar m(x)\bigl(\bar Y(x),1-\bar Y(x)\bigr)
 =\bar q(x).
\]

In particular, prescribing $\bar Y$ at pressure $p_0$ specifies the
entire equilibrium, including its pure-phase regions. 

Now, because $\bar Y$ may be discontinuous, the corresponding densities $(\bar\rho,\bar n)$ might be discontinuous as well, and are not right choice for the comparison state in the relative entropy (because they cannot be differentiated). To resolve this issue we construct a comparison state evolving together with the flow.
Given a weak solution $(q,u)$, we transport the equilibrium mass
fraction $\bar Y$ with its velocity $u$. We denote the transported scalar by $\psi$
and set

\[
 \psi(0,x)=\bar Y(x),\qquad Q(t,x)=q_i(\psi(t,x)).
\]

\begin{figure}[htb]
\centering
\begin{tikzpicture}[
  x=1.32cm,y=1.04cm,>=stealth,
  every node/.style={font=\small,inner sep=2pt,text=black},
  fraction ray/.style={draw=black!65,densely dotted,line width=.55pt},
  energy comparison/.style={draw={rgb,255:red,0;green,91;blue,123},line width=1.2pt},
  label comparison/.style={draw={rgb,255:red,96;green,70;blue,130},
                            dash pattern=on 4pt off 2pt,line width=1.2pt}]
  \coordinate (O) at (0,0);
  \coordinate (B) at (1.80,2.25);
  \coordinate (C) at (4.60,.85);
  \coordinate (W) at (5.45,2.88);
  \draw[->,black!80] (O) -- (7.15,0) node[right] {$\rho$};
  \draw[->,black!80] (O) -- (0,3.68) node[above] {$n$};
  \draw[black!65,line width=.65pt] (0,3.15) -- (B) (C) -- (6.30,0);
  \node[above right] at (.07,3.05) {$p_{\rm a}=p_0$};
  \draw[black!80] (0,3.15) -- (-.08,3.15) node[left] {$\rho_-^0$};
  \draw[black!80] (6.30,0) -- (6.30,-.09) node[below] {$\rho_+^0$};
  \node[below left] at (O) {$0$};
  \draw[fraction ray] (O) -- (B);
  \draw[fraction ray] (O) -- (C);
  \node[above left,inner sep=1pt] at (.85,1.0625) {$s=\bar Y$};
  \node[below,inner sep=1pt] at (2.85,.5266) {$s=\psi$};
  \draw[label comparison] (B) -- (C);
  \draw[energy comparison] (C) -- (W);
  \draw[draw=black,fill=white,line width=.85pt] (B) circle[radius=2.45pt];
  \fill[black] ([xshift=-2.1pt,yshift=-2.1pt]C) rectangle
               ([xshift=2.1pt,yshift=2.1pt]C);
  \fill[black] (W) circle[radius=2.4pt];
  \node[above right] at (B) {$\bar q=q_{\rm a}(\bar Y)$};
  \node[right,xshift=2pt,yshift=3pt] at (C) {$Q=q_{\rm a}(\psi)$};
  \node[right,xshift=2pt] at (W) {$q=(\rho,n)$};
  \draw[energy comparison] (.30,-.82) -- (.95,-.82)
    node[right,xshift=2pt,font=\footnotesize] {relative energy};
  \draw[label comparison] (3.68,-.82) -- (4.33,-.82)
    node[right,xshift=2pt,font=\footnotesize] {transport of $\psi$};
\end{tikzpicture}
\caption[Comparison states on an algebraic isobar]{The two comparisons at a fixed
$(t,x)$ for the algebraic closure. The isobar has equation
$\rho/\rho_+^0+n/\rho_-^0=1$, where $\rho_\pm^0$ are the intrinsic phase
densities at pressure $p_0$. The rays select the equilibrium $\bar q$ and the
transported state $Q$ by their mass fractions. The solid and dashed
segments indicate the differences $q-Q$ and $Q-\bar q$, respectively.
Their spatial norms are controlled by relative energy and by transport
of the initial label.}
\label{fig:isobar-comparison}
\end{figure}
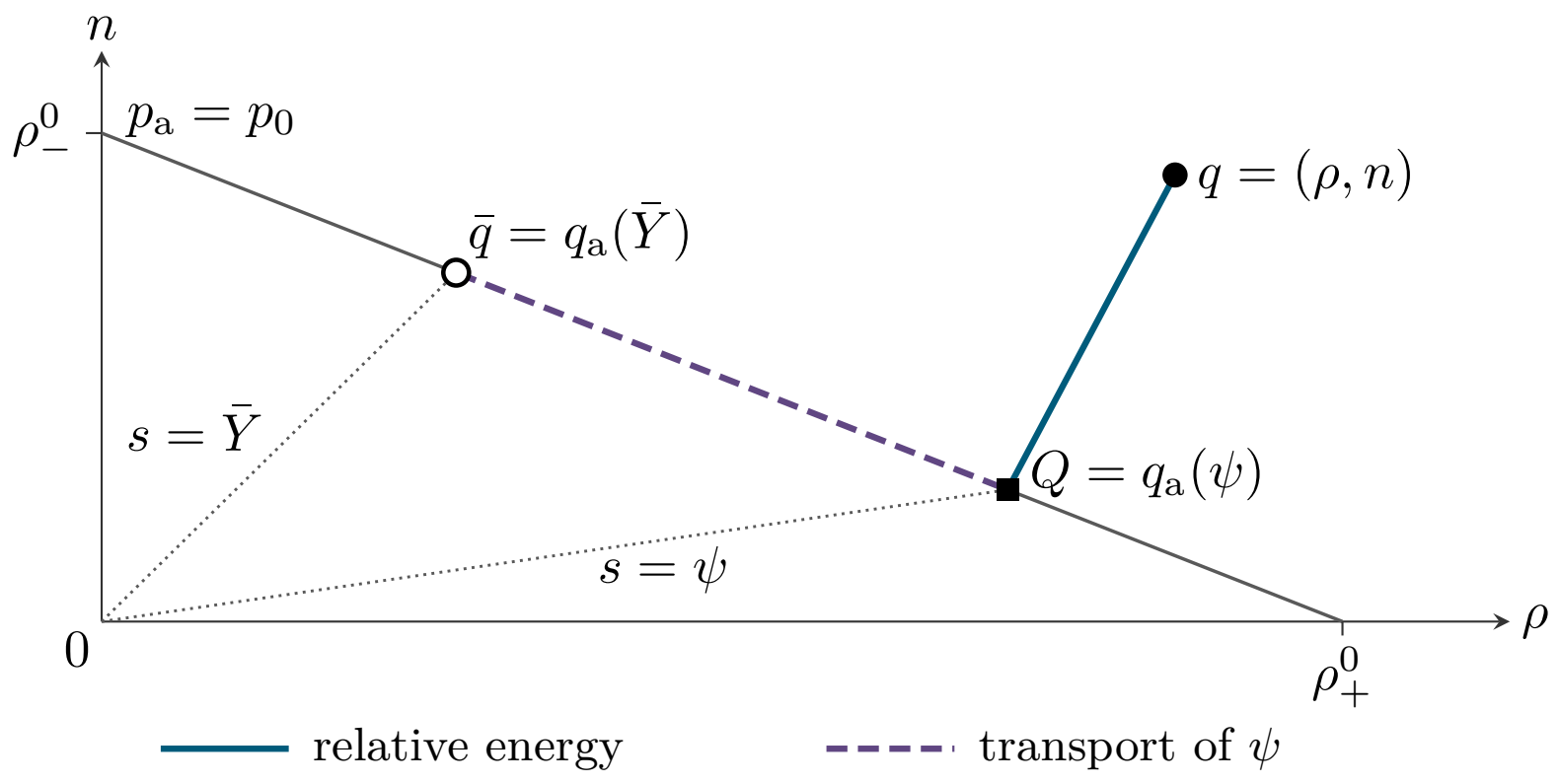

The comparison field $Q$ starts from $\bar q$ even when the initial
densities $q_0$ are perturbed. At later times
$Q$ lies on the same isobar and its position there is selected by
$\psi(t,x)$. Figure~\ref{fig:isobar-comparison} shows the two differences
to be estimated in the decomposition
\[
                     q-\bar q=(q-Q)+(Q-\bar q).
\]

This choice of the reference state allows us to use the relative energy to estimate the distance from $q$ to
$Q$ without differentiating the prescribed spatial profile.
Indeed, for a prescribed potential $\J=\H$ or $\J=\U$, the pressure identity $D\J(Q)\cdot Q-\J(Q)=p_0$ yields that the relative energy functional reduces to
\[
\begin{aligned}
     \J(q\mid Q)
 &= \J(q)-\J(Q)-D\J(Q)\cdot(q-Q)\\
 &=\J(q)-D\J(Q)\cdot q+p_0.
\end{aligned}
\]
Boundedness of the right hand side then follows from the energy and conservation of the middle terms that  are linear in the partial densities, with
coefficients that are continuous functions of the transported label.

For the explicit additive pressure, the relative energy associated with the physical potential $\H$ already
distinguishes the two densities. For the algebraic closure, the energy $\U$ is affine
along a constant-pressure segment and cannot distinguish its different
compositions. We therefore add to the physical relative energy a term $\tfrac12\int_\Om m|Y(q)-\psi|^2\dd x$, where $Y(q)=\rho/m$ for
$m>0$ supplies this missing control. This term measures the
difference between the mass fractions of the solution and its
comparison state. Related augmented relative energies appear
in~\cite{Lebot26,LLMPZ}.

It remains to return from $Q$ to the prescribed equilibrium. For a
sequence with vanishing initial relative energy, write
$Q^k=q_i(\psi^k)$. The relative-energy estimate gives
$q^k-Q^k\to0$ in $L^\infty(0,T;L^1(\Om))$ and, through viscous
dissipation, $u^k\to0$ in $L^2(0,T;H^1_0(\Om))$. All labels start
from the same $\bar Y$. The transport identities for $\psi^k$ and
$(\psi^k)^2$ then give $\psi^k\to\bar Y$ strongly in
$L^\infty(0,T;L^2(\Om))$. Since $q_i$ is Lipschitz on $[0,1]$, it
follows that $Q^k\to q_i(\bar Y)=\bar q$ in the same space. Combining
the two comparisons gives $q^k\to\bar q$ in $L^\infty(0,T;L^1(\Om))$.
The relative energy also controls $(\rho^k)^\gamma+(n^k)^\Gamma$ on
sets of large total density, which yields convergence at the stated
energy exponents.

\medskip

The rest of the paper is organised as follows.
Section~\ref{sec:main-results} introduces the weak-solution framework,
the steady states and the two stability theorems.
Section~\ref{sec:potentials} derives the identities for the physical
and composition energies. Section~\ref{sec:transport} constructs the
transported label, proves the weighted mass identities and establishes
strong convergence of labels when the velocities tend to zero.
Section~\ref{sec:estimates} proves the two relative-energy estimates.
Finally, Section~\ref{sec:proof} converts these estimates into the
stability and convergence statements of the main theorems.

\section{Formulation of the main results}\label{sec:main-results}
\subsection{Weak solutions}

We use the framework of finite-energy weak solutions in the sense of Wen~\cite{Wen}.
\begin{definition}[Global weak solution]\label{def:weak-solution}
A triple $(\rho,n,u):(0,\infty)\times\Om\to\C\times\R^3$ is a finite-energy weak solution of \eqref{system} with data \eqref{boundary-data} if the following conditions hold on every finite time interval $(0,T)$.

\begin{itemize}
\item the initial data satisfy
\begin{equation}\label{data}
 \rho_0\ge0,\quad n_0\ge0,\quad
 \rho_0\in L^\gamma(\Om),\quad n_0\in L^\Gamma(\Om),\quad
 \frac{M_0}{\sqrt{m_0}}\in L^2(\Om),
\end{equation}
where $m_0=\rho_0+n_0$, $M_0=0$ on $\{m_0=0\}$, and the quotient is defined to be zero there.
\item the densities and velocity satisfy
\begin{equation}\label{reg}
 \begin{gathered}
 \rho\in L^\infty(0,T;L^\gamma(\Om)),\qquad
 n\in L^\infty(0,T;L^\Gamma(\Om)),\qquad
 \rho,n\in L^2(\QT),\\
 \sqrt m\,u\in L^\infty(0,T;L^2(\Om)),\qquad
 u\in L^2(0,T;H^1_0(\Om;\R^3));
 \end{gathered}
\end{equation}
\item 
the momentum equation, including its initial datum, holds in the form
\begin{equation}\label{weakmomentum}
 \begin{aligned}
 &\int_0^T\!\!\int_\Om
  mu\cdot\partial_t\boldsymbol\varphi
  +(mu\otimes u):\nabla\boldsymbol\varphi
  +p(q)\diver\boldsymbol\varphi
  -\Sstress(\nabla u):\nabla\boldsymbol\varphi\dd x\dd t\\
 &\qquad+\int_\Om M_0\cdot\boldsymbol\varphi(0)\dd x=0
 \end{aligned}
\end{equation}
for every $\boldsymbol\varphi\in
C_c^1([0,T)\times\Om;\R^3)$.
\item the continuity equations, with their initial terms, hold after zero
extension to $\R^3$, i.e. for $z=\rho,n$,
\begin{equation}\label{weakmass}
 \int_0^T\!\!\int_\Om z\partial_t\varphi+zu\cdot\nabla\varphi
 \dd x\dd t+\int_\Om z_0\varphi(0)\dd x=0,
 \qquad \varphi\in C_c^1([0,T)\times\R^3).
\end{equation}
\item let $V=\H$ for \eqref{explicit} and $V=\U$ for \eqref{closure}.
The energy and dissipation,
\[
 E_V(t)=\int_\Om\left(\tfrac12m|u|^2+V(q)\right)\dd x,
\]
\begin{equation}\label{diss}
    \Diss(t)=\int_\Om\Sstress(\nabla u):\nabla u\dd x
\end{equation}
satisfy
\begin{equation}\label{ebergyV}
    E_V(t)+\int_0^t\Diss(\tau)\dd\tau\le E_V(0)
\end{equation} 
for almost every $t\in(0,T)$.
\end{itemize}

Here
\[
 E_V(0)=\int_\Om\left(\frac{|M_0|^2}{2m_0}+V(q_0)\right)\dd x,
\]
with the quotient defined as in \eqref{data}.
\end{definition}


For independent $\gamma,\Gamma\ge9/5$, Wen~\cite[Theorem~1.2]{Wen}
constructs global solutions with these properties for both pressure
laws and all data \eqref{data}, without domination of either density
by the other. The space--time $L^2$ bound follows from
\cite[Lemma~5.1 and Remark~1.3]{Wen}.

\subsection{\texorpdfstring{Parametrisation of the steady states}{Parametrisation of the steady states}}\label{sec:reconstruction}

In this section we introduce the steady states and their parametrisations for each of the
pressure laws. At a fixed equilibrium pressure $p_0>0$, we will use  the mass fraction $s\in[0,1]$ mentioned earlier to
determines the total density for each presure law.

\begin{definition}[Explicit-pressure steady state]\label{Def:SS1}
\label{def:explicit-reconstruction}
Fix $p_0>0$ and $\gamma,\Gamma>1$. \\

\noindent A {\emph{steady state}} to \eqref{system} with \eqref{explicit} at pressure $p_0$ is a measurable
pair $\qbar:=(\bar\rho,\bar n):\Om\to\C$ with
\begin{equation}\label{explicit-equilibrium}
 \bar\rho^\gamma+\bar n^\Gamma=p_0\quad\text{a.e. in }\Om,
 \qquad \bar u=0.
\end{equation}

\noindent For $s\in[0,1]$,  define the total density $m_{\rm e}(s)>0$ by
\begin{equation}\label{explicit-parametrisation}
 (s m_{\rm e}(s))^\gamma+((1-s)m_{\rm e}(s))^\Gamma=p_0,
\end{equation}
and the {\emph{reconstruction map}}  $\qe(s)$ by
\begin{equation}
     \qe(s):=m_{\rm e}(s)(s,1-s).
\end{equation}
\end{definition}

\begin{definition}[Algebraic-pressure steady state]\label{Def:SS2}
\label{def:algebraic-reconstruction}
Fix $p_0>0$, $A_+,A_->0$ and $\gamma,\Gamma>1$.\\

\noindent A {\emph{steady state}} to \eqref{system} with \eqref{closure} at pressure $p_0$ is a measurable pair $\qbar:=(\bar\rho,\bar n):\Om\to\C$ satisfying:
\begin{equation}\label{bar_alpha}
    (\bar\rho,\bar n)=\bigl(\bar\alpha(x)\rho_+^0,
               (1-\bar\alpha(x))\rho_-^0\bigr)
\end{equation}
for some $\bar\alpha\in L^\infty(\Om;[0,1])$, and 
\begin{equation}\label{equilibrium}
 \rho_+^0=(p_0/A_+)^{1/\gamma},\qquad
 \rho_-^0=(p_0/A_-)^{1/\Gamma},\qquad \bar u=0.
\end{equation}

\noindent For $s\in[0,1]$, define the total density $m_{\rm a}(s)>0$ by
\begin{equation}\label{parametrisation_m}
 m_{\rm a}(s)\left(\frac{s}{\rho_+^0}
                  +\frac{1-s}{\rho_-^0}\right)=1,
\end{equation}
and the {\emph{reconstruction map}}  $\qa(s)$ by
\begin{equation}\label{parametrisation_q}
 \qa(s):=m_{\rm a}(s)(s,1-s).
\end{equation}

\end{definition}

Note that both definitions are well posed, meaning that for every $s\in[0,1]$ $m_i(s)$ for $i\in\{\rm{e},\rm{a}\}$ is the unique solution of equations \eqref{explicit-parametrisation} and \eqref{parametrisation_m}, respectively. 
Moreover, for either pressure law, the mass fraction $s$ parametrises the entire
isobar 
$$\mathcal K_i=\{q\in\C:p_i(q)=p_0\}.$$ 
In
\eqref{explicit-parametrisation} the pressure increases from zero to
infinity with the total density, and its derivative is positive at
$m_{\rm e}(s)$. The implicit function theorem thus gives
$m_{\rm e}\in C^1([0,1])$, while \eqref{parametrisation_m} gives
$m_{\rm a}(s)$ explicitly.  The corresponding  $q_i$ maps are also $C^1([0,1])$, their image is exactly $\mathcal K_i$. These sets are thus compact and do not contain $q=(0,0)$, but they may contain the pure phase points, see also discussion in Section \ref{sec:potentials}.

For either steady state $\qbar=(\bar\rho,\bar n)$ from the definition above, we will always denote
\[
 \bar m:=\bar\rho+\bar n,\qquad
 \bar Y:=\frac{\bar\rho}{\bar m}.
\]
Note that for both definitions, since $m_i$ is positive and continuous on $[0,1]$, $\bar m$ is bounded away from zero, hence $\bar Y$ is well defined. Moreover, it follows from the uniqueness of $m_i$ for $i\in\{\rm{e},\rm{a}\}$,  that one has
\begin{equation}\label{bar0}
    m_i(\bar Y(x))=\bar m(x),\quad q_i(\bar Y(x))= \bar q(x) \quad \text{for a.e.}\ x\in\Omega.
\end{equation}
    Note also that for the algebraic closure, the reference mass fraction $\bar Y$ and
volume fraction $\bar\alpha$ in \eqref{bar_alpha} are two different, but related objects. Indeed, we have
    \begin{equation}\label{initiallabel}
 \bar Y=\frac{\bar\rho}{\bar m}
 =\frac{\bar\alpha\rho_+^0}
 {\bar\alpha\rho_+^0+(1-\bar\alpha)\rho_-^0}.
\end{equation}

\subsection{Relative energies for transported reference states}
Given the velocity $u$, we construct a bounded label $\psi$ satisfying
\begin{equation}\label{label}
 \partial_t\psi+\diver(u\psi)=\psi\diver u,
 \qquad \psi(0)=\psi_0,\qquad 0\le\psi_0\le1.
\end{equation}
The choice $\psi_0=\bar Y$ recovers the prescribed equilibrium through
\eqref{bar0} at the initial time,
\begin{equation}\label{bar1}
    m_i( \psi_0(x))=\bar m(x),\quad q_i(\psi_0(x))= \bar q(x) \quad \text{for a.e.}\ x\in\Omega.
\end{equation}

For a nonvacuum reference state $q_\circ=(\rho_\circ,n_\circ)\neq(0,0)$ and a general potential $\J$, we will write
\[
 \J(q\mid q_\circ)=\J(q)-\J(q_\circ)-D\J(q_\circ)\cdot(q-q_\circ),
\]
where $D=[\partial_\rho,\partial_n]$ for $(\rho,n)\in (0,\infty)^2$. At the pure-phase reference states ($q_\circ=(0,n_\circ)$ or $q_\circ=(\rho_\circ,0)$), and the explicit pressure case $D\J=D\H$ is understood by continuous extension  from the interior of $\C$. 
For the algebraic closure we use the local extensions constructed in
Section~\ref{sec:potentials}, instead.
 
 The two theorems use, respectively, the
physical potential $\H$ of \eqref{explicitH} and the augmented potential
\begin{equation}\label{potentialsG}
    \F(q)=\U(q)+\kappa\G(q),\quad \kappa>0,\quad \G(q)=\frac{\rho^2}{2m}\quad (m>0),\quad \G(0)=0.
\end{equation}
The corresponding relative energies are
\begin{equation}\label{relativeH}
 \E^\H_\psi(t)=\int_\Om\frac12m|u|^2+\H(q\mid\qe(\psi))\dd x,
\end{equation}
and
\begin{equation}\label{relativeFmoving}
 \E^{\F}_\psi(t)
 =\int_\Om\frac12m|u|^2+\F(q\mid \qa(\psi))\dd x,
\end{equation}
respectively. In particular, note that each of this functionals compares arbitrary state $q$ to a transported one,
$\qe(\psi)$ or $\qa(\psi)$, rather than the fixed measurable profile. 
Its pressure is $p_0$ even when its composition $\psi_0=\bar Y$ is merely
measurable.

Below, we formulate our two main results, in which 
$\X=(W^{1,\infty}_0(\Om))^*$ is the dual of the space of
Lipschitz functions on $\overline{\Om}$ with zero boundary trace, equipped
with the $W^{1,\infty}$ norm.

\subsection{Main result for the explicit pressure}\label{Sec:2.3}

Our stability result for arbitrary measurable equilibria and the explicit pressure law reads as follows.
\begin{theorem}[Explicit pressure]
\label{thm:explicit}
Fix $T>0$, $p_0>0$ and $\gamma,\Gamma\ge9/5$, and let $\qbar$ satisfy
\eqref{explicit-equilibrium}. Let $(\rho,n,u)$ be a finite-energy
weak solution for \eqref{explicit} in the sense of
Definition~\ref{def:weak-solution}, and put
\[
 \delta_0=\int_\Om\frac{|M_0|^2}{2m_0}+\H(q_0\mid\qbar)\dd x.
\]
There is a label solving \eqref{label} with $\psi_0=\bar Y$
such that, for almost every $t\in(0,T)$,
\begin{equation}\label{explicitestimate}
 \E^\H_\psi(t)+\int_0^t\Diss(\tau)\dd\tau\le\delta_0,
\end{equation}
for $\E^\H_\psi$ defined in \eqref{relativeH}, and $\Diss$ defined in \eqref{diss}. 
For $\delta_0\le1$,
\begin{equation}\label{explicitrate}
 \begin{aligned}
 \norm u_{L^2_tH^1_0}+\norm{mu}_{L^\infty_tL^1_x}
      &\le C\delta_0^{1/2},\\
 \sup_{0\le t\le T}\bigl(\norm{\rho(t)-\bar\rho}_\X
                    +\norm{n(t)-\bar n}_\X\bigr)
      &\le C_T\omega_{\rm e}(\delta_0),
 \end{aligned}
\end{equation}
where 
\[
 \omega_{\rm e}(\delta_0)=\delta_0^{1/\max\{2,\gamma\}}
                         +\delta_0^{1/\max\{2,\Gamma\}}.
\]
For any sequence of these solutions with $\delta_0^k\to0$ and the
same fixed $\qbar$,
\begin{equation}\label{explicitconvergence}
 \begin{aligned}
 u^k&\to0 &&\text{in }L^2(0,T;H^1_0),\\
 (\rho^k+n^k)u^k&\to0 &&\text{in }L^\infty(0,T;L^1),\\
 (\rho^k,n^k)&\to(\bar\rho,\bar n)
       &&\text{in }C([0,T];\X\times\X),\\
 \rho^k&\to\bar\rho &&\text{strongly in }L^\infty(0,T;L^\gamma),\\
 n^k&\to\bar n &&\text{strongly in }L^\infty(0,T;L^\Gamma).
 \end{aligned}
\end{equation}
Moreover, $\psi^k\to\bar Y$ in $L^\infty(0,T;L^r(\Om))$ for
every finite $r\ge1$. 
\end{theorem}

\begin{remark}
    The constants in \eqref{explicitrate}  depend on 
$\gamma,\Gamma,p_0$, the viscosity coefficients and the domain,
and $C_T$ also depends on $T$. They do not depend
on spatial regularity of $\qbar$, and hold uniformly over measurable  reference profiles at pressure $p_0$.
\end{remark}


\subsection{Main result for the algebraic closure}

Our second main result concerning stability of arbitrary equilibria for the algebraic pressure closure reads as follows.
\begin{theorem}[Algebraic closure]\label{thm:algebraic}
Fix $T>0$, $\gamma,\Gamma\ge9/5$, $A_+,A_->0$, $p_0>0$ and $\kappa>0$.
Let $\bar\alpha\in L^\infty(\Om;[0,1])$ and define $\qbar$ by
\eqref{bar_alpha}--\eqref{equilibrium}. Let $(\rho,n,u)$ be a
finite-energy weak solution for \eqref{closure} in the sense of
Definition~\ref{def:weak-solution}, and put
\[
 \delta_0=\int_\Om\frac{|M_0|^2}{2m_0}
               +\F(q_0\mid\qbar)\dd x.
\]
There is a label satisfying \eqref{label} with $\psi_0=\bar Y$
such that, for almost every $t\in(0,T)$,
\begin{equation}\label{algebraicestimate}
 \E^{\F}_\psi(t)+\int_0^t\Diss(\tau)\dd\tau\le\delta_0,
\end{equation}
for $\E^\F_\psi$ defined in \eqref{relativeFmoving}, and $\Diss$ defined in \eqref{diss}. 
For $\delta_0\le1$,
\begin{equation}\label{algebraicrate}
 \begin{aligned}
 &\norm u_{L^2_tH^1_0}+\norm{mu}_{L^\infty_tL^1_x}\\
 &\qquad+\sup_{0\le t\le T}\bigl(
 \norm{\rho(t)-\bar\rho}_\X+\norm{n(t)-\bar n}_\X\bigr)
 \le C_T\delta_0^{1/2}.
 \end{aligned}
\end{equation}
For any sequence of these solutions with $\delta_0^k\to0$ and the
same fixed $\bar\alpha$,
\begin{equation}\label{algebraicconvergence}
 \begin{aligned}
 u^k&\to0 &&\text{in }L^2(0,T;H^1_0),\\
 (\rho^k+n^k)u^k&\to0 &&\text{in }L^\infty(0,T;L^1),\\
 (\rho^k,n^k)&\to(\bar\rho,\bar n)
       &&\text{in }C([0,T];\X\times\X),\\
 \rho^k&\to\bar\rho &&\text{strongly in }L^\infty(0,T;L^\gamma),\\
 n^k&\to\bar n &&\text{strongly in }L^\infty(0,T;L^\Gamma).
 \end{aligned}
\end{equation}
Moreover, for every $1\le r<\infty$,
\begin{equation}\label{alphaconvergence}
 \psi^k\to\bar Y,\qquad \alpha^k\to\bar\alpha
 \quad\text{strongly in }L^\infty(0,T;L^r(\Om)).
\end{equation}
\end{theorem}

\begin{remark}
The convergence in \eqref{alphaconvergence} holds for every measurable
choice of $\alpha^k\in[0,1]$ on the vacuum set
    The physical volume fraction $\alpha^k\in[0,1]$  in \eqref{alphaconvergence}  may be chosen in  arbitrary measurable way on the vacuum set. The constants in \eqref{algebraicrate} depend on the
constitutive parameters, $p_0,\kappa$, viscosity, domain and $T$, not
on the regularity of $\bar\alpha$.
In both theorems, individual density $L^2(\QT)$ bounds justify the
transport identities but do not enter the stability constants.
\end{remark}

The inclusion of pure phases in the latter result gives a  connection
with bubbly configurations. For example, let $\bar\alpha=\mathbf1_E$ for any measurable
$E\subset\Om$. The two phases then occupy complementary sets and
$\bar q=(\rho_+^0\mathbf1_E,\rho_-^0\mathbf1_{\Om\setminus E})$.
In this case \eqref{alphaconvergence} controls
\[
 \|\alpha^k-\mathbf1_E\|_{L^1(\Omega)}
 =\int_E(1-\alpha^k)\,dx
  +\int_{\Omega\setminus E}\alpha^k\,dx,
\]
namely the amount of the first phase missing from its reference region
or present outside it, even if the perturbed state allows mixing.
Our result thus can be understood as stability in phase volume, not stability of bubble shape.
For related results tracking bubble geometry or controlling an interface
error in the presence of surface tension, see Burtea--G\'erard-Varet
\cite{BGV26} and Fischer--Hensel~\cite{FH20}, respectively.


\section{Thermodynamic structure and coercivity}
\label{sec:potentials}
In this section, we derive the pressure identities, the convexity properties of the energy
potentials, and  the relative-potential identities for both pressure laws, allowing any state \(q\in\mathcal C\) and any nonvacuum reference state \(q_\circ\in\mathcal C\setminus\{0\}\). These formulas enter the relative-energy
estimates in Section~\ref{sec:estimates} and the density estimates in
Section~\ref{sec:proof} with \(q_\circ=q_i(\psi)\).

All derivatives in this section are derivatives in the \emph{density
variables}, not spatial or time derivatives. We write $D_q=(\partial_\rho,\partial_n)$ or simply
$D\J$ to denote  $D_q\J$. 

\subsection{The explicit energy potential}
For $\H$ in \eqref{explicitH}, direct differentiation in $\rho$ and $n$
gives
\begin{equation}
 D\H(q)=\left(\frac\gamma{\gamma-1}\rho^{\gamma-1},
                 \frac\Gamma{\Gamma-1}n^{\Gamma-1}\right),
 \qquad q\cdot D\H(q)-\H(q)=p_{\rm e}(q).\label{Hidentity}
\end{equation}
Therefore, for every $q\in\C$ and $q_\circ\in\C\setminus\{0\}$, the identity
at $q_\circ$ gives
\begin{equation}\label{H:rel}
   \H(q\mid q_\circ)=\H(q)-\H(q_\circ)-D\H(q_\circ)\cdot(q-q_\circ)= \H(q)- D\H(q_\circ)\cdot q+p_{\rm e}(q_\circ).  
\end{equation}

The scalar functions $\rho\mapsto\rho^\gamma/(\gamma-1)$ and
$n\mapsto n^\Gamma/(\Gamma-1)$ are strictly convex on $[0,\infty)$.
Their sum $\H$ is therefore strictly convex on $\C$, including the
axes. It follows from \eqref{H:rel} that $\H(q\mid q_\circ)\ge0$ for every
$q\in\C$ and $q_\circ\in\C\setminus\{0\}$, with equality if and only
if $q=q_\circ$.

At states with both components positive,
\[
 D_q^2\H(q)=
 \begin{pmatrix}\gamma\rho^{\gamma-2}&0\\0&\Gamma n^{\Gamma-2}\end{pmatrix}
\]
is positive definite. We do not use a positive-definite Hessian of
$\H$ at a pure-phase state.

Finally, $D\H$ is continuous on $\C$, so $D\H(\qe(s))$, for $\qe$ defined in Definition~\ref{Def:SS1},
is continuous on $[0,1]$. It need not be Lipschitz at a pure-phase endpoint, but only its continuity will
be used later in the proof (for the weights used in the proof of Proposition~\ref{prop:contact}.).


\subsection{The algebraic energy potential}
The pressure formula in the algebraic closure case \eqref{closure} is implicit, which means that derivatives of the internal energy are also given implicitly. In particular, the lemma below shows that the gradient
of $\U$ depends only on the pressure, and its Hessian has a one-dimensional
kernel tangent to the isobar. This motivates adding the term $\kappa\G$, which preserves the pressure
identity and gives a positive definite Hessian at every nonvacuum state,
including the pure phases. 

\begin{lemma}[Energy at a general state]
\label{lem:physical-gradient}
Let $q=(\rho,n)\in\C$ and $q_\circ=(\rho_\circ,n_\circ)\in\C\setminus\{0\}$. The pressure $p=p_{\rm a}(q)$  and the physical potential $\U=\U(q)$ are well defined in the neighbourhood of  $q_\circ$, and
\begin{equation}\label{DU}
     D\U(q_\circ)=\bigl(H_+'(\rho_+(p_\circ)),H_-'(\rho_-(p_\circ))\bigr),
\end{equation}
where $p_\circ=p_{\rm a}(q_\circ)$. The pressure identity at the reference state is
\begin{equation}\label{Uform}
    q_\circ\cdot D\U(q_\circ)-\U(q)=p_{\rm a}(q_\circ).
\end{equation}

In particular
\begin{equation}\label{Uqq0}
 \U(q\mid q_\circ)=\U(q)-\U(q_\circ)-D\U(q_\circ)\cdot(q-q_\circ)= \U(q)- D\U(q_\circ)\cdot q+p_{\rm a}(q_\circ).
\end{equation}
The relative potential $\U(q\mid q_\circ)$ is nonnegative, with
equality  iff $p_{\rm a}(q)=p_\circ$.
Moreover, for
\[
 v_p=\left(\frac1{\rho_+(p)},\frac1{\rho_-(p)}\right),\qquad
 B(q)=\frac{\rho\rho_+'(p)}{\rho_+(p)^2}
       +\frac{n\rho_-'(p)}{\rho_-(p)^2}>0,
\]
we have
\begin{equation}\label{Uidentities}
 \begin{gathered}
 D^2\U(q_\circ)=\frac{v_{p_\circ}\otimes v_{p_\circ}}{B(q_\circ)}.
 \end{gathered}
\end{equation}
\end{lemma}

\begin{proof}
\emph{Part 1: The pressure extension.}
For a trial pressure $\pi>0$, define
\begin{equation}\label{Phi}
     \Phi(\rho,n,\pi)
 =\frac{\rho}{\rho_+(\pi)}+\frac{n}{\rho_-(\pi)}-1,
 \qquad (\rho,n,\pi)\in\R^2\times(0,\infty).
\end{equation}

The functions $\rho_+(\pi)=(\pi/A_+)^{1/\gamma}$ and
$\rho_-(\pi)=(\pi/A_-)^{1/\Gamma}$ are smooth and strictly
increasing. For fixed nonnegative $q=(\rho,n)\ne0$, the sum before
$-1$ decreases strictly from infinity to zero as $\pi$ increases.
Consequently, $\Phi(\rho,n,\pi)=0$ has exactly one positive root, namely
$p_{\rm a}(q)$.

To justify differentiation, we first compute $\partial_\pi \Phi$,
\[
 \partial_\pi\Phi(\rho_\circ,n_\circ,p_\circ)
 =-\frac{\rho_\circ\rho_+'(p_\circ)}{\rho_+(p_\circ)^2}
  -\frac{n_\circ\rho_-'(p_\circ)}{\rho_-(p_\circ)^2}=B(q_\circ)<0.
\]
Note that the sign follows from the fact that at least one numerator must be positive because $q_\circ\neq0$. Since $\Phi$ is smooth on the
open set $\R^2\times(0,\infty)$, the implicit function theorem on yields smooth positive root $p^{\rm ext}$ on a neighbourhood
of $q$, including when $q$ lies on an axis. We have $\Phi(q,p^{\rm ext}(q))=0$, and by uniqueness, $p^{\rm ext}=p_{\rm a}$.

\emph{Part 2: Extension and derivative of the energy potential.}
Set $\rho_\pm=\rho_\pm(p)$ and use $zH_\pm'(z)-H_\pm(z)=p_\pm(z)$,
where $p_+(z)=A_+z^\gamma$ and $p_-(z)=A_-z^\Gamma$. Then
\begin{equation}\label{newU}
 \begin{aligned}
 \U(q)
 &=\alpha\bigl[\rho_+H_+'(\rho_+)-p_+(\rho_+)\bigr]
   +(1-\alpha)\bigl[\rho_-H_-'(\rho_-)-p_-(\rho_-)\bigr]\\
 &=\rho H_+'(\rho_+(p))+nH_-'(\rho_-(p))-p.
 \end{aligned}
\end{equation}
Here we used $\alpha\rho_+=\rho$, $(1-\alpha)\rho_-=n$,
$\alpha+(1-\alpha)=1$ and $p_+=p_-=p$. Replacing $p$ by the local root above gives a smooth extension of
$\U$.

 Since
$p_\pm(\rho_\pm(\pi))=\pi$ and
$H_\pm''(z)=p_\pm'(z)/z$, we have
\begin{equation}\label{Hpi}
 \frac{\mathrm d}{\mathrm d\pi}H_\pm'(\rho_\pm(\pi))
 =H_\pm''(\rho_\pm(\pi))\rho_\pm'(\pi)
 =\frac{p_\pm'(\rho_\pm(\pi))}{\rho_\pm(\pi)}
   \frac1{p_\pm'(\rho_\pm(\pi))}
 =\frac1{\rho_\pm(\pi)}.
\end{equation}
Differentiating \eqref{newU} in the density variables now gives
\[
 \begin{aligned}
 \partial_\rho\U(q)
 &=H_+'(\rho_+(p))+
   \left[\frac{\rho}{\rho_+(p)}+\frac{n}{\rho_-(p)}-1\right]
       \partial_\rho p
 =H_+'(\rho_+(p)),\\
 \partial_n\U(q)
 &=H_-'(\rho_-(p))+
   \left[\frac{\rho}{\rho_+(p)}+\frac{n}{\rho_-(p)}-1\right]
       \partial_n p
 =H_-'(\rho_-(p)),
 \end{aligned}
\]
where the bracket is zero by \eqref{closure}. This proves \eqref{DU}, and \eqref{newU}
gives \eqref{Uform}. Applying this pressure identity at $q_\circ$ in
the definition of the relative potential proves \eqref{Uqq0} for every
state $q\in\C$.

This calculation is valid
also for the local extension of $\U$, and it proves the gradient formula at every non-vacuum state (but including the pure-phase points). 
Substituting these formulas verifies \eqref{Uform} by direct computation.  

\emph{Part 3: Hessian computation.} The chain rule applied to $\Phi(\rho,n,p_{\rm a}(\rho,n))=0$, defined in \eqref{Phi}, gives
\[
 \frac1{\rho_+(p)}-B(q)\partial_\rho p_{\rm a}=0,\qquad
 \frac1{\rho_-(p)}-B(q)\partial_n p_{\rm a}=0.
\]
Hence $Dp_{\rm a}=v_p/B$. Using the pressure derivative of
$H_\pm'(\rho_\pm(p))$ computed in \eqref{Hpi}, we can now differentiate
of $D\U$ from \eqref{DU} in the density variables $(\rho,n)$ as before, which leads to
\[
 D^2\U=v_p\otimes Dp_{\rm a}=\frac{v_p\otimes v_p}{B(q)}.
\]
These formulas also hold at pure-phase states through the same local
extensions, and prove \eqref{Uidentities}.
They show in particular that $D^2\U$ is continuous on
$\C\setminus\{0\}$. The extensions $p_{\rm a}(0)=\U(0)=0$
are continuous. Indeed, one of $\alpha$ and $1-\alpha$ is at
least $1/2$, so
\[
 0\le p_{\rm a}(q)\le A_+(2\rho)^\gamma+A_-(2n)^\Gamma,
 \qquad 0\le\U(q)\le C p_{\rm a}(q).
\]
Both quantities tend to zero as $q\to0$. The nonnegative
Hessian and continuity at zero also establish convexity of
$\U$ on all of $\C$.

For $q\ne0$, let $p=p_{\rm a}(q)$. By \eqref{Hpi}, the function
$\pi\mapsto\rho H_+'(\rho_+(\pi))+nH_-'(\rho_-(\pi))-\pi$ has
derivative $\Phi(q,\pi)$. Its increment from $p_\circ$ to $p$ equals
$\U(q\mid q_\circ)$ by \eqref{DU}, \eqref{Uqq0} and \eqref{newU}.
Thus
\[
 \U(q\mid q_\circ)=\int_{p_\circ}^{p}\Phi(q,\pi)\dd\pi.
\]
Since $\Phi(q,\cdot)$ is strictly decreasing and vanishes at $p$, the
integral is positive whenever $p\ne p_\circ$ and is zero when
$p=p_\circ$. At vacuum, \eqref{Uqq0} gives
$\U(0\mid q_\circ)=p_\circ>0$.

\end{proof}

\begin{remark}
  By \eqref{Uidentities}, $D^2\U$ has rank one and  by direct computation we check that
$D^2\mathcal U(q)[(\rho_+,-\rho_-),(\rho_+,-\rho_-)]=0.$ Therefore \(D^2\mathcal U\) is positive semidefinite, not positive definite. This is precisely why two distinct states at the same pressure can have \(\mathcal U(q\mid q_\circ)=0\), and why the augmented potential includes the composition term \(\kappa\mathcal G\) introduced below.
\end{remark}

\begin{lemma}[Properties of artificial potential $\G$]
Let $q=(\rho,n)\in\C$ and $q_\circ=(\rho_\circ,n_\circ)\in\C\setminus\{0\}$.
Set $m=\rho+n$, $m_\circ=\rho_\circ+n_\circ$ and
$Y_\circ=\rho_\circ/m_\circ$. For the potential $\G$ introduced in
\eqref{potentialsG}, we have

\begin{align}
 D\G(q_\circ)&=\bigl(Y_\circ-\tfrac12Y_\circ^2,-\tfrac12Y_\circ^2\bigr),
       \label{DG}\\
 q_\circ\cdot D\G(q_\circ)-\G(q_\circ)&=0.\label{Ghom}
\end{align}

With $Y(q)=\rho/m$ for $m>0$ and $Y(0)=0$, the relative potential is
given on all of $\C$ by

\begin{equation}\label{Grel}
 \G(q\mid q_\circ)=\frac m2\lvert Y(q)-Y_\circ\rvert^2.
\end{equation}

Its value at $q=0$ is zero. The Hessian of $\G$ at the reference state is

\begin{equation}\label{D2G}
 D^2\G(q_\circ)=\frac1{m_\circ^3}
 \begin{pmatrix}n_\circ^2&-\rho_\circ n_\circ\\
                 -\rho_\circ n_\circ&\rho_\circ^2\end{pmatrix}.
\end{equation}
\end{lemma}
\begin{proof}
The proof follows by direct computation, for example, $\partial_\rho \G=\rho/m-\rho^2/(2m^2)$ and
$\partial_n\G=-\rho^2/(2m^2)$, which gives \eqref{DG} and \eqref{Ghom}.
Next, observing that
\[D\G(q)=(Y(q)-\tfrac12Y(q)^2,-\tfrac12Y(q)^2),\]
formula \eqref{Ghom} further implies that
\[
 \begin{aligned}
 \G(q\mid q_\circ)&={\G(q)}-D\G(q_\circ)\cdot q\\
  &=\frac m2Y(q)^2-Y_\circ \rho+\frac m2Y_\circ^2\\
 &=\frac m2Y(q)^2-mY_\circ Y(q)+\frac m2Y_\circ^2,
 \end{aligned}
\]
which proves \eqref{Grel}. 
A second differentiation of $D\G$ gives the formula for the Hessian \eqref{D2G}.
\end{proof}

We are now ready to come back to our total energy potential defined in \eqref{potentialsG}.

\begin{lemma}[Strict convexity of the augmented potential]
Let $q\in\C$, $q_\circ=(\rho_\circ,n_\circ)\in\C\setminus\{0\}$ and
$\kappa>0$. Set $m_\circ=\rho_\circ+n_\circ$ and
$p_\circ=p_{\rm a}(q_\circ)$. The augmented potential
$\F=\U+\kappa\G$ has positive definite Hessian at $q_\circ$.
For every $\xi=(\xi_\rho,\xi_n)\in\R^2\setminus\{0\}$,

\begin{equation}\label{Fidentities}
 D^2\F(q_\circ)[\xi,\xi]
 =\frac{(v_{p_\circ}\cdot\xi)^2}{B(q_\circ)}
  +\kappa\frac{(n_\circ\xi_\rho-\rho_\circ\xi_n)^2}{m_\circ^3}>0.
\end{equation}
Moreover
\begin{equation}\label{Fform}
\begin{gathered}
       q_\circ\cdot D\F(q_\circ)-\F(q_\circ)=p_\circ,\\
 \F(q\mid q_\circ)=
 \U(q\mid q_\circ)+\kappa \G(q\mid q_\circ).
\end{gathered}
\end{equation}
For every $q\in\C$, $\F(q\mid q_\circ)\ge0$, with equality if and only
if $q=q_\circ$.
In particular, $\F(0\mid q_\circ)=p_\circ$.
\end{lemma}

\begin{proof}

Adding the two Hessians \eqref{Uidentities} and \eqref{D2G} gives \eqref{Fidentities}. 
To see 
positive definiteness of $D^2\F(q)$ directly, fix $q\ne0$ and suppose $D^2\F(q)[\xi,\xi]=0$ at
$\xi=(\xi_\rho,\xi_n)$. Since
$\rho_\pm'(p)>0$,
$B(q)$ must be positive, and so are $m$ and
$\kappa$. Thus, both squares must vanish:
\[
 \frac{\xi_\rho}{\rho_+(p)}+\frac{\xi_n}{\rho_-(p)}=0,
 \qquad n\xi_\rho-\rho\xi_n=0.
\]
The second equality says $\xi=t(\rho,n)$ for some $t\in\R$, including
when one partial density is zero. Substituting into the first yields
\[
 0=t\left(\frac{\rho}{\rho_+(p)}+
                 \frac{n}{\rho_-(p)}\right)=t
\]
by \eqref{closure}. Thus $\xi=0$. This proves positive definiteness.
The pressure identity in \eqref{Fform} follows from \eqref{Uform}
and \eqref{Ghom}. The second identity follows by linearity in the
potential.

The local extensions of $\U$ and the smooth formula for $\G$
on $\{m>0\}$ show that $D^2\F$ is continuous on
$\C\setminus\{0\}$. Since $0\le\G(q)\le m/2$,
$\F$ is continuous at zero and convex on all of $\C$.
At $q=0$, \eqref{Uqq0} gives $\U(0\mid q_\circ)=p_\circ$ and
\eqref{Grel} gives $\G(0\mid q_\circ)=0$.
For $q\ne0$, Lemma~\ref{lem:physical-gradient} and \eqref{Grel}
show that the two nonnegative terms in \eqref{Fform} vanish together
exactly when $p_{\rm a}(q)=p_\circ$ and $Y(q)=Y(q_\circ)$. At fixed
positive pressure the mass fraction determines the density pair uniquely
by \eqref{parametrisation_m} and \eqref{parametrisation_q}.
\end{proof}

\section{Transport and stability of the label \texorpdfstring{$\psi$}{psi}}\label{sec:transport}
We now state a few identities true for any weak solution $(\rho,n,u)$ and a transport label $\psi$.

\begin{lemma}[Nonlinear labelled masses]\label{lem:transport}
Let $(\rho,n,u)$ satisfy \eqref{reg} and \eqref{weakmass}.
For every $\psi_0\in L^\infty(\Om;[0,1])$, there exists a label $0\le\psi\le1$
solving \eqref{label} in the sense of distributions. It may be extended by zero outside
$\Om$. For each $b\in C([0,1])$
\begin{align}
 \partial_tb(\psi)+\diver(ub(\psi))
     &=b(\psi)\diver u,\label{labelrenormalised}\\
 \partial_t(zb(\psi))+\diver(zub(\psi))&=0,
       \qquad z=\rho,n,\label{products}
\end{align}
in the sense of distributions on on $(0,T)\times\R^3$with the corresponding initial data $b(\psi_0)$ and $z_0b(\psi_0)$, respectively.

In addition,
\begin{equation}\label{Gtransport}
 \partial_t\G(q)+\diver(\G(q)u)=0,\qquad \G(q)|_{t=0}=\G(q_0),
\end{equation}
holds in the sense of distributions on
$(0,T)\times\R^3$ after zero extension.
In particular, the integrals of $\G(q)$ and of $zb(\psi)$,
$z=\rho,n$, are conserved.
\end{lemma}

\begin{proof} This is a quite standard consequence of the renormalization theory of DiPerna and Lions \cite{DL}.
In particular, for $b\in C^1([0,1])$, the proof of \eqref{labelrenormalised} can be found
Burtea and Zatorska~\cite[Lemma~3.1]{BZjoint} with
$h=\psi$ and $f=\psi\diver u$. The weighted identity \eqref{products}
can be deduced from~\cite[Proposition~3.3]{Novotny20}
applied to $z$ and the transported label $\psi$. For the underlying
joint chain rule and its formulation with a source term for the
fraction, see \cite[Proposition~3.1]{Novotny20}
and \cite[Proposition~3.2]{BZjoint}, respectively.
Uniform approximation gives the stated identities for continuous $b$.

To obtain \eqref{Gtransport}, we can again apply ~\cite[Proposition~3.3]{Novotny20}
to the densities $m=\rho+n$ and $\rho$. Since $0\le\rho\le m$,
the ratio $Y=\rho/m$, set to zero at vacuum, is a bounded transported
label. The product rule with density $m$ and weight $Y^2/2$ therefore
gives the continuity equation for $\G(q)=mY^2/2$. The cited
time-integrated identities include the initial data, thus testing the corresponding
continuity equations with constant functions on
$\overline\Om$ gives the claimed conservations.

\end{proof}

Our next result identifies the limit of labels $\psi^k$ corresponding to the sequence of weak solutions $\rho^k,n^k,u^k$ for which the velocity sequence converges to 0, i.e.
$\norm{u^k}_{L^2_tH^1_0}\to0$.
\begin{lemma}[Strong stability of a bounded label at zero velocity]
\label{lem:labelstability}
Fix $\psi_0\in L^\infty(\Om;[0,1])$. Let $\psi^k$ be labels
from Lemma~\ref{lem:transport}, all with initial value $\psi_0$. Suppose $u^k\to0$ in $L^2(0,T;H^1_0(\Om))$.
Then, for every finite $r\ge1$,
\begin{equation}\label{labelstrong}
 \psi^k\to\psi_0\quad\text{in }L^\infty(0,T;L^r(\Om)).
\end{equation}
\end{lemma}

\begin{proof}
Write $\varepsilon_k=\norm{u^k}_{L^2_tH^1_0}\to0$.
For a fixed $\varphi\in C_c^\infty(\Omega)$, \eqref{label} gives
\[
 \int_\Om(\psi^k(t)-\psi_0)\varphi\dd x
 =\int_0^t\!\!\int_\Om
 \psi^ku^k\cdot\nabla\varphi+\psi^k(\diver u^k)\varphi\dd x\dd\tau.
\]
By Cauchy--Schwarz and Poincar\'e inequalities we thus get 
\begin{equation}\label{labelfirstmoment}
 \esssup_t\left|\int_\Om(\psi^k(t)-\psi_0)\varphi\dd x\right|
 \le C_T\norm\varphi_{W^{1,\infty}}\varepsilon_k.
\end{equation}
Next use \eqref{labelrenormalised} with $b(Y)=Y^2$ and tested by
spatial cutoff equal to one near $\overline\Om$. Since $\psi^k$
vanishes outside $\Om$ and $u$ has zero trace,
\begin{equation}\label{labelsecondmoment}
 \int_\Om\bigl[(\psi^k(t))^2-\psi_0^2\bigr]\dd x
 =\int_0^t\!\!\int_\Om(\psi^k)^2\diver u^k\dd x\dd\tau,
\end{equation}
so that
\begin{equation}\label{4.7}
    \operatorname*{ess\,sup}_{0<t<T}
\left|\int_\Omega\bigl[(\psi^k(t))^2-\psi_0^2\bigr]\,dx\right|
\le C_T\varepsilon_k.
\end{equation}

Next, expanding the square gives
\begin{equation}\label{convL2}
     \norm{\psi^k(t)-\psi_0}_{L^2}^2
 =\int_\Om\bigl[(\psi^k(t))^2-\psi_0^2\bigr]\dd x
       -2\int_\Om\psi_0(\psi^k(t)-\psi_0)\dd x.
\end{equation}
The first term is controlled by \eqref{4.7}. To control the second one, we want to use \eqref{labelfirstmoment} with $\phi=\psi_0$, which is not regular enough. 
Choosing \[
\varphi_j\in C_c^\infty(\Omega),
\qquad
\|\varphi_j-\psi_0\|_{L^1}\longrightarrow0,
\] 
we may further split
\[
\begin{aligned}
\int_\Omega\psi_0(\psi^k-\psi_0)\,dx
={}&
\int_\Omega(\psi_0-\varphi_j)(\psi^k-\psi_0)\,dx+\int_\Omega\varphi_j(\psi^k-\psi_0)\,dx.
\end{aligned}
\]
The first is small because $|\psi^k-\psi_0|\le1$,
the second is small due to \eqref{labelfirstmoment}.
Combining the arguments together \eqref{convL2} is estimated as follows
\begin{equation}\label{labelapproximation}
 \esssup_t\norm{\psi^k(t)-\psi_0}_{L^2}^2
 \le2\norm{\psi_0-\varphi_j}_{L^1}
      +C_T\bigl(1+\norm{\varphi_j}_{W^{1,\infty}}\bigr)\varepsilon_k.
\end{equation}
We first let $k\to\infty$ and then $j\to\infty$, which proves \eqref{labelstrong}
for $r=2$.  The convergence in $L^\infty_tL^r_x$ follows by interpolation.
\end{proof}

\section{The two relative-energy estimates}\label{sec:estimates}

The purpose of this section is to prove relative energy estimates \eqref{explicitestimate} and \eqref{algebraicestimate} for both types of pressures, respectively, and for transported reference states.
\subsection{Relative energy for the explicit pressure}
\begin{proposition}[Explicit pressure]
\label{prop:contact}
Let $(\rho,n,u)$ be a finite-energy weak solution with the explicit
pressure law. For any label from Lemma~\ref{lem:transport}, the relative energy
functional \eqref{relativeH} satisfies
\begin{equation}\label{contactestimate}
 \E^\H_\psi(t)+\int_0^t\Diss(\tau)\dd\tau
       \le\E^\H_{\psi_0}(0)
       \quad\text{for almost every }t\in(0,T).
\end{equation}
In particular, for $\psi_0=\bar Y$ we obtain \eqref{explicitestimate}.
\end{proposition}
\begin{proof}
From Definition \ref{Def:SS1}, we obtain
\[
\begin{aligned}
p_{\mathrm e}(q_{\mathrm e}(s))
&=p_{\mathrm e}\bigl(sm_{\mathrm e}(s),(1-s)m_{\mathrm e}(s)\bigr)\\
&=\bigl(sm_{\mathrm e}(s)\bigr)^\gamma
+\bigl((1-s)m_{\mathrm e}(s)\bigr)^\Gamma\\
&=p_0.
\end{aligned}
\]
Therefore, plugging to \eqref{H:rel} $q_\circ=\qe(s)$, we obtain
\begin{equation}\label{affine}
\begin{aligned}
   \H(q\mid\qe(s))= & \H(q)- D\H(\qe(s))\cdot q+p_{\rm e}(\qe(s))\\
   =&\H(q)-b_\rho(s)\rho-b_n(s)n+p_0,
\end{aligned}
\end{equation}
where we denoted
\[
 b_\rho(s)=D_\rho \H(\qe(s))=\frac\gamma{\gamma-1}(m_{\rm e}(s)s)^{\gamma-1},
 \qquad
 b_n(s)=D_n \H(\qe(s))=\frac\Gamma{\Gamma-1}(m_{\rm e}(s)(1-s))^{\Gamma-1}.
\]
In particular, by construction, both functions $b_\rho(\cdot)$ and $ b_n(\cdot)$ are continuous on $[0,1]$ and can be used in \eqref{products}, thus 
\[
 \int_\Om\rho(t)b_\rho(\psi(t))\dd x
   =\int_\Om\rho_0b_\rho(\psi_0)\dd x,\qquad
 \int_\Om n(t)b_n(\psi(t))\dd x
   =\int_\Om n_0b_n(\psi_0)\dd x.
\]
And so, taking now $s=\psi$, we verify
\begin{equation}
\begin{aligned}
\E^\H_\psi(t)&=\int_\Om\frac12m|u|^2+\H(q\mid\qe(\psi))\dd x\\
&=\int_\Om \frac12m|u|^2+ \H(q)-b_\rho(\psi)\rho-b_n(\psi)n+p_0  \dd x\\
&\leq \int_\Om \frac{|M_0|^2}{2m_0}+ \H(q_0)-b_\rho(\psi_0)\rho_0-b_n(\psi_0)n_0+p_0  \dd x- \int_0^t\Diss(\tau)\dd\tau \\
&=\int_\Om\frac{|M_0|^2}{2m_0}+\H(q_0\mid\qe(\psi_0))\dd x- \int_0^t\Diss(\tau)\dd\tau\\
&=\E^\H_{\psi_0}(0) - \int_0^t\Diss(\tau)\dd\tau,
\end{aligned}
\end{equation}
which proves \eqref{contactestimate}.
If $\psi_0=\bar Y$, then
$\qe(\bar Y)=\bar q$ by \eqref{bar0}, and the initial energy is $\delta_0$.

\end{proof}
\begin{remark}
Let us stress that
\[
\psi_0=\bar Y\ \text{does not mean}\ q_0=\bar q.
\]
The initial value of $\psi$ is chosen from the reference equilibrium $\bar q$, not from the perturbed initial densities. The initial data for the weak solution \(q_0,u_0\) may differ from the equilibrium $(\bar q,0)$; \(\delta_0\) measures that difference.
\end{remark}

\subsection{Relative energy for the algebraic closure}
We start this section with evaluating energy at the reference state parametrised by $s\in[0,1]$, as in Definition \ref{Def:SS2}.

\begin{lemma}[Energy at the reference state]
\label{lem:reference-energy}
Let $p_0>0$, set $\rho_\pm^0=\rho_\pm(p_0)$, and let
$\qa(s)=m_{\rm a}(s)(s,1-s)$ be the reference pair from
\eqref{parametrisation_q}. For every $s\in[0,1]$,
\[
 p_{\rm a}(\qa(s))=p_0,\qquad
 \alpha(\qa(s))=
 \frac{s\rho_-^0}{s\rho_-^0+(1-s)\rho_+^0},
\]
and
\[
 \begin{aligned}
 D\U(\qa(s))
 &=\bigl(H_+'(\rho_+^0),H_-'(\rho_-^0)\bigr):= c_0.
 \end{aligned}
\]
In particular
\begin{equation}\label{UqqY}
    \U(q\mid \qa(s))= \U(q)- c_0\cdot q+p_0:=W_0(q),
\end{equation}
\begin{equation}\label{GqqY}
    \G(q\mid \qa(s))= \frac{ m}{2}|Y(q)-s|^2,
\end{equation}
and
\begin{equation}\label{statefractionidentity}
 \F(q\mid \qa(s))=W_0(q)+\frac{\kappa m}{2}|Y(q)-s|^2.
\end{equation}
\end{lemma}

\begin{proof}
Fix a nonzero pair \(q=(\rho,n)\). From Lemma \ref{lem:physical-gradient} $p=p_{\rm a}(q)$ is well defined. It is thus the unique positive $p$ satisfying
\begin{equation}\label{A}
{
\frac{\rho}{(p/A_+)^{1/\gamma}}
+
\frac{n}{(p/A_-)^{1/\Gamma}}
=1.
}
\end{equation}
Thus, to prove that a particular pair has pressure \(p_0\), it suffices to verify \eqref{A} with \(p=p_0\).

Take $m_{\rm a}(s)$, $q_{\rm a}(s)$ as in Definition \ref{Def:SS2}.
For this pair, the left-hand side of \eqref{A}, evaluated at \(p=p_0\), is
\[
\begin{aligned}
\frac{m_{\rm a}s}{(p_0/A_+)^{1/\gamma}}
+\frac{m_{\rm a}(1-s)}{(p_0/A_-)^{1/\Gamma}}
=
m_{\rm a}\left(\frac{s}{\rho_+^0}
+\frac{1-s}{\rho_-^0}\right)=1,
\end{aligned}
\]
where in the first equality we used also that
$
\rho_+^0=(p_0/A_+)^{1/\gamma}$, and $
\rho_-^0=(p_0/A_-)^{1/\Gamma}$.

Therefore, \(p_0\) solves the pressure equation for \(q_{\mathrm a}(s)\). Since that equation has a unique positive solution,
\[
{p_{\mathrm a}(q_{\mathrm a}(s))=p_0.}
\]

Because
\(\rho_+(p)=\left(\frac{p}{A_+}\right)^{1/\gamma},\)
we naturally have $\rho_+(p_{\mathrm a}(q_{\mathrm a}(s)))=\rho_+(p_0)=\rho_+^0$.
The reconstruction
$\alpha(q)=\rho/(\rho_+(p_{\rm a}(q)))$ now gives
\[
 \begin{aligned}
 \alpha(\qa(s))
 =\frac{m_{\rm a}s}{\rho_+^0}
 =\frac{s/\rho_+^0}{s/\rho_+^0+(1-s)/\rho_-^0}
 =\frac{s\rho_-^0}{s\rho_-^0+(1-s)\rho_+^0}.
 \end{aligned}
\] 

Substituting $q=\qa(s)$ into \eqref{DU}, we now verify that
\[
 \begin{aligned}
 D\U(\qa(s))
 &=\bigl(H_+'(\rho_+(p_{\rm a}(\qa(s)))),
          H_-'(\rho_-(p_{\rm a}(\qa(s))))\bigr)\\
 &=\bigl(H_+'(\rho_+^0),H_-'(\rho_-^0)\bigr)=c_0.
 \end{aligned}
\]

Finally, evaluating \eqref{Uqq0} at $q_\circ=\qa(s)$, we obtain
\begin{equation}
\begin{aligned}
     \U(q\mid \qa(s))= &\U(q)- D\U(\qa(s))\cdot q+p_{\rm a}(\qa(s))\\
     =& \U(q)- c_0\cdot q+p_0,
\end{aligned}
\end{equation}
which gives \eqref{UqqY}.

Similarly, substituting $q_\circ=\qa(s)$ to \eqref{Grel} we verify
\begin{equation}
\begin{aligned}
     \G(q\mid \qa(s))=&\frac m2|Y(q)-Y(\qa(s))|^2\\
     =& \frac m2 |Y(q)-s|^2,
\end{aligned}
\end{equation}
where we used that $Y(\qa(s))=\frac{m_{\rm a}(s)s}{m_{\rm a}(s)(s+1-s)}=s$. Formula \eqref{statefractionidentity} is just the corresponding sum of above.

\end{proof}



Before proving our final result -- inequality \eqref{algebraicestimate}, we introduce the following notation:
\begin{equation}\label{splitfunctionals}
 \begin{aligned}
 \mathcal A(t)&=\int_\Om\frac12m|u|^2+W_0(q)\dd x,
 &\mathcal B_\psi(t)&=\frac12\int_\Om m|Y(q)-\psi|^2\dd x.
 \end{aligned}
\end{equation}
Note that the relative energy functional introduced in \eqref{relativeFmoving} can be now expressed as
\begin{equation}
\begin{aligned}
 \E^{\F}_\psi(t)
 &=\int_\Om\left(\frac12m|u|^2+\F(q\mid \qa(\psi))\right)\dd x\\
 &=\int_\Om\left(\frac12m|u|^2+ W_0(q)+\frac{\kappa m}{2}|Y(q)-\psi|^2 \right)\dd x\\
 &=\mathcal A(t) +\kappa\mathcal B_\psi(t).  
\end{aligned}
\end{equation}
Inequality \eqref{algebraicestimate} follows from two stronger assertions.

\begin{proposition}
\label{prop:algebraicglobal}
Under the hypotheses of Theorem~\ref{thm:algebraic}, for almost every
$t\in(0,T)$, 
$\mathcal A$ satisfies 
\begin{align}
 \mathcal A(t)+\int_0^t\Diss(\tau)\dd\tau
     &\le\mathcal A(0),\label{algebraicphysical}
\end{align}
independently of $\psi$. For any $\psi$ from Lemma~\ref{lem:transport},
the functional
$\mathcal B_\psi(t)$ is conserved
\begin{align}
 \mathcal B_\psi(t)&=\mathcal B_{\psi_0}(0).\label{algebraiccomposition}
\end{align}
In particular, $\psi_0=\bar Y$ gives \eqref{algebraicestimate}.
\end{proposition}

\begin{proof}
Recalling definition of $W_0$ \eqref{UqqY} we obtain
\begin{equation}
\begin{aligned}
  \mathcal A(t)=&\int_\Om\left(\frac12m|u|^2+\U(q)- c_0\cdot q+p_0\right)\dd x\\
  =&E_\U(t)-c_0\cdot\int_\Om q\dd x+p_0|\Om|
  \end{aligned}
\end{equation}
Since partial masses are conserved, energy inequality \eqref{ebergyV} implies
\eqref{algebraicphysical}. 

Direct expansion gives
\begin{equation}\label{compositionexpansion}
 \frac m2|Y(q)-\psi|^2=\G(q)-\rho\psi+\frac m2\psi^2.
\end{equation}
The integral of $\G(q)$ is conserved by \eqref{Gtransport}.
The integrals of the other two terms are conserved by \eqref{products} with $b(s)=s$ and
$b(s)=s^2$, using $m=\rho+n$. Hence, for almost every $t$,
\begin{equation}
   \mathcal B_\psi(t)=\mathcal B_{\psi_0}(0).
\end{equation}
Adding $\kappa$ times this identity to the
estimate \eqref{algebraicphysical} proves
\begin{equation}\label{contactestimateF}
 \E^{\F}_\psi(t)+\int_0^t\Diss(\tau)\dd\tau
       \le\E^{\F}_{\psi_0}(0)
       \quad\text{for almost every }t\in(0,T).
\end{equation}
Choosing $\psi_0=\bar Y$ and using $\qa(\bar Y)=\bar q$ from
\eqref{bar0} identifies the right-hand side with $\delta_0$.
\end{proof}

\begin{remark}[Separate physical and composition controls]
The physical estimate for $\mathcal A(t)$ is autonomous as well as the transported composition defect $\mathcal B_\psi(t)$. There is no feedback between the two
bounds. 
This special separation relies on a zero-velocity and constant-pressure for the reference state. Were these constraints removed, one would face coupled estimates like those used for
comparison with a general evolving strong solution in
Li--Luk\'a\v cov\'a-Medvid'ov\'a--Pokorn\'y--Zatorska~\cite{LLMPZ}.
\end{remark}


\section{Proof of the stability theorems}\label{sec:proof}

The relative-energy inequalities \eqref{explicitestimate} and
\eqref{algebraicestimate} follow from Propositions~\ref{prop:contact}
and \ref{prop:algebraicglobal}, using the reconstruction identity
\eqref{bar1}. We now prove the remaining stability and convergence
statements. We first estimate the distance of the densities to the
transported reference state. Lemma~\ref{lem:labelstability} then
identifies its limit with the prescribed equilibrium.  The constants below depend only on the fixed parameters and the domain, are uniform over the reference profiles at pressure $p_0$. In particular, there is no restriction
on the spatial regularity of the reference profile.

\subsection{Control of the density differences}

The two potentials require different estimates near a pure phase.
For the explicit pressure we use its scalar powers, whereas for the
algebraic closure we use the positive Hessian of $\F$.

\begin{lemma}[$L^1$ control for the explicit pressure]
\label{lem:explicitL1}
Let $q_\circ:\Om\to\mathcal K_{\rm e}$ and $q:\Om\to\C$ be
measurable, and suppose
\[
 \eta:=\int_\Om\H(q\mid q_\circ)\dd x\le1.
\]
Then
\begin{equation}\label{explicitL1}
 \norm{q-q_\circ}_{L^1(\Om)}
 \le C\left(\eta^{1/\max\{2,\gamma\}}
                 +\eta^{1/\max\{2,\Gamma\}}\right)
 =C\omega_{\rm e}(\eta).
\end{equation}

\end{lemma}

\begin{proof}
Since $\H$ in \eqref{explicitH} is a sum of two similar scalar potentials $h_\gamma(\rho)=\rho^\gamma/(\gamma-1)$ and $h_\Gamma(n)=n^\Gamma/(\Gamma-1)$, it suffices to estimate each one of them separately.

By definition, the reference steady state satisfies
$0\le\rho_\circ\le p_0^{1/\gamma}$, and
\[
 0\le\int_\Om h_\gamma(\rho\mid\rho_\circ)\dd x\le\eta.
\]
Taylor's formula with integral remainder reads
\begin{equation}\label{TR}
 h_\gamma(\rho\mid\rho_\circ)
 =\gamma|\rho-\rho_\circ|^2\int_0^1(1-\theta)
       \bigl(\rho_\circ+\theta(\rho-\rho_\circ)\bigr)^{\gamma-2}\dd\theta.
\end{equation}

We consider two cases depending on the value of $\gamma$.

\noindent{\emph{Case 1.}} Suppose $1<\gamma\le2$. Choose a fixed sufficiently large
$K>p_0^{1/\gamma}$. On $\{\rho\le K\}$, every positive point of the
segment in the integral is at most $K$. Consequently,
\[
 h_\gamma(\rho\mid\rho_\circ)
 \ge \frac\gamma2 K^{\gamma-2}|\rho-\rho_\circ|^2.
\]
On $\{\rho>K\}$, the formula
\[
 h_\gamma(\rho\mid\rho_\circ)
 =\frac{\rho^\gamma}{\gamma-1}
   -\frac\gamma{\gamma-1}\rho_\circ^{\gamma-1}\rho+\rho_\circ^\gamma
\]
shows that the leading power dominates the linear term, uniformly
for the bounded reference $\rho_\circ$. Increasing $K$ gives
$|\rho-\rho_\circ|\le C h_\gamma(\rho\mid\rho_\circ)$ there. Therefore
Cauchy--Schwarz on the first set yields
\[
 \int_\Om|\rho-\rho_\circ|\dd x
 \le C\left(\int_{\{\rho\le K\}}h_\gamma(\rho\mid\rho_\circ)\dd x\right)^{1/2}
       +C\int_{\{\rho>K\}}h_\gamma(\rho\mid\rho_\circ)\dd x
 \le C(\sqrt\eta+\eta)\le C\sqrt\eta.
\]

\noindent{\emph{Case 2.}} Suppose now $\gamma>2$, then
\begin{itemize}
    \item for  $\rho\geq \rho_\circ$ we have $\rho_\circ+\theta(\rho-\rho_\circ)\geq \theta|\rho-\rho_\circ|$,
    \item for $\rho<\rho_\circ$ we have $\rho_\circ+\theta(\rho-\rho_\circ)\geq(1-\theta)|\rho-\rho_\circ|$.
\end{itemize}
Using either
lower bound in \eqref{TR} gives
\[
 h_\gamma(\rho\mid\rho_\circ)\ge c_\gamma|\rho-\rho_\circ|^\gamma,\]
and thus also
 \[\int_\Om|\rho-\rho_\circ|\dd x
 \le |\Om|^{1-1/\gamma}
       \left(\int_\Om|\rho-\rho_\circ|^\gamma\dd x\right)^{1/\gamma}
 \le C\eta^{1/\gamma}.
\]
Applying the same estimates to $h_\Gamma(n\mid n_\circ)$ and adding
proves \eqref{explicitL1}.

\end{proof}
\begin{remark}
    Note that the above proof, no positive-definite Hessian at a pure-phase reference is required.
\end{remark}
\begin{remark}\label{rem:6.1}
If both components of $q_\circ$ are bounded below by a positive
constant $a_*$, the right-hand side of \eqref{explicitL1} improves to
$C(a_*)\sqrt\eta$. Indeed, to see it for the $\rho$ component, assume that $\rho_\circ\ge a_*>0$ and $\gamma>2$, restrict the
remainder integral \eqref{TR} to $0\le\theta\le1/2$. On that interval
$\rho_\circ+\theta(\rho-\rho_\circ)\ge a_*/2$, so
$h_\gamma(\rho\mid\rho_\circ)\ge c|\rho-\rho_\circ|^2$.
Cauchy--Schwarz gives the improved square-root bound. 
\end{remark}

\begin{lemma}[$L^1$ control for the algebraic closure]
\label{lem:algebraicL1}
Let $q_\circ:\Om\to\mathcal K_{\rm a}$ and $q:\Om\to\C$ be
measurable, and set
\[
 \eta:=\int_\Om\F(q\mid q_\circ)\dd x<\infty.
\]
Then
\begin{equation}\label{singleL1}
 \norm{q-q_\circ}_{L^1(\Om)}\le C(\sqrt\eta+\eta).
\end{equation}
In particular, the right-hand side is at most $C\sqrt\eta$ when
$\eta\le1$.
\end{lemma}

\begin{proof}
For $q\ne0$, the closure relation \eqref{closure} gives
\[
 A_+\rho^\gamma+A_-n^\Gamma
 =p_{\rm a}(q)\bigl(\alpha^\gamma+(1-\alpha)^\Gamma\bigr),
 \qquad
 \U(q)=p_{\rm a}(q)
 \left(\frac\alpha{\gamma-1}+\frac{1-\alpha}{\Gamma-1}\right).
\]
Because both brackets involving $\alpha$ are bounded above and bounded away
from zero, we have
\[
 c(\rho^\gamma+n^\Gamma)\le\U(q)\le C(\rho^\gamma+n^\Gamma).
\]
Together with $0\le\G(q)=\frac12 \frac{\rho^2}{m}\le m/2$, this proves that 
\[
 c(\rho^\gamma+n^\Gamma)\le\F(q)\le C(\rho^\gamma+n^\Gamma+m).
\]
In particular, $\F$ is continuous at $q=0$, with value zero.

Recall that every reference point is given by $q_\circ=(\alpha_\circ\rho_+^0,
(1-\alpha_\circ)\rho_-^0)$ for some $\alpha_\circ\in[0,1]$, thus

\[
 \min\{\rho_+^0,\rho_-^0\}
 \le\rho_\circ+n_\circ
 \le\max\{\rho_+^0,\rho_-^0\}.
\]

We therefore consider separately the case when $q$ is essentially close to $q_0$, i.e. $\{\rho+n\leq K\}$ and when $q$ is in the residual set, i.e. $\{\rho+n> K\}$ and proceed similarly to Case 1 of the previous lemma.

On $\{\rho+n\leq K\}$ we use Taylor's expansion and positive definiteness of 
$D^2\F$ to get 
\[
 \F(q\mid q_\circ)\ge
 C_K|q-q_\circ|^2,
\]
and on $\{\rho+n> K\}$ directly from \eqref{Fform} it follows that

\[
 \F(q\mid q_\circ)=\F(q)-D\F(q_\circ)\cdot q+p_0
 \ge c(\rho^\gamma+n^\Gamma)-Cm.
\]
Thus, on one hand, making $K$ sufficiently large and knowing that $\gamma,\Gamma>1$ gives  $\F(q\mid q_\circ)>m$. On the other hand, we always have $|q-q_\circ|\le m+\rho_\circ+n_\circ\le2m$, thus in particular
\[
 |q-q_\circ|\le2m
 \le2\F(q\mid q_\circ).
\]

Finally,  Cauchy--Schwarz gives
\[
 \begin{aligned}
 \int_\Om|q-q_\circ|\dd x
 &\le C_K|\Om|^{1/2}
       \left(\int_{\{m\le K\}}\F(q\mid q_\circ)\dd x\right)^{1/2}
       +2\int_{\{m>K\}}\F(q\mid q_\circ)\dd x\\
 &\le C(\sqrt\eta+\eta).
 \end{aligned}
\]

\end{proof}

\subsection{Velocity, mass fluxes and the negative-norm estimates}\label{sec:negative-norm}

Fix one of the steady states in Theorems~\ref{thm:explicit} and
\ref{thm:algebraic}, and a weak solution with $\delta_0\le1$.
Choose the label from Lemma~\ref{lem:transport} with
$\psi_0=\bar Y$. By \eqref{bar1}, the initial relative energy is
exactly $\delta_0$. Applying the preceding lemmas at $t=0$ gives
\begin{equation}\label{initialestimate}
 \norm{q_0-\bar q}_{L^1}
 \le
 \begin{cases}
 C\omega_{\rm e}(\delta_0),&\text{for the explicit pressure},\\
 C\sqrt{\delta_0},&\text{for the algebraic closure}.
 \end{cases}
\end{equation}
Since $\bar q$ is bounded, it follows that
$\int_\Om m_0\dd x\le C$. The two continuity equations, tested
with a spatial cutoff equal to one near $\overline\Om$, give
\[
 \int_\Om\rho(t)\dd x=\int_\Om\rho_0\dd x,
 \qquad
 \int_\Om n(t)\dd x=\int_\Om n_0\dd x.
\]
In particular, the same bound holds for $\int_\Om m(t)\dd x$.

The estimates from Section~\ref{sec:estimates} imply
\begin{equation}\label{velocitybound}
 \esssup_{0<t<T}\int_\Om m|u|^2\dd x\le2\delta_0,
 \qquad \int_0^T\Diss(t)\dd t\le\delta_0.
\end{equation}
Thus, by Poincar\'e's
inequality and the first bound in \eqref{velocitybound} we may deduce
\begin{equation}\label{fluxbound}
 \begin{aligned}
 \norm u_{L^2(0,T;H^1_0)}&\le C\sqrt{\delta_0},\\
 \norm{\rho u(t)}_{L^1}+\norm{nu(t)}_{L^1}
 &=\int_\Om m|u|\dd x\\
 &\le\left(\int_\Om m_0\dd x\right)^{1/2}
       \left(\int_\Om m|u|^2\dd x\right)^{1/2}
 \le C\sqrt{\delta_0}.
 \end{aligned}
\end{equation}
This proves the velocity and momentum estimates \eqref{explicitrate}, \eqref{algebraicrate} in both theorems.

We next estimate the densities in $\X$. For $z=\rho,n$ and a
smooth constant-in-time test function $\varphi$, \eqref{weakmass} gives
\[
 \int_\Om\bigl(z(t)-z_0\bigr)\varphi\dd x
 =\int_{0}^t\!\!\int_\Om zu\cdot\nabla\varphi\dd x\dd\tau.
\]
Taking the supremum over  $\varphi\in W^{1,\infty}_0:\  \|\varphi\|_{W^{1,\infty}}=1$, we get
\begin{equation*}
 \norm{z(t)-z_0}_\X
 \le\int_{0}^t\norm{zu(\tau)}_{L^1}\dd\tau
 \le Ct\sqrt{\delta_0}.
\end{equation*}

Using $\norm f_\X\le\norm f_{L^1}$, by triangle inequality, we obtain
\begin{equation}\label{negativeestimate}
 \begin{aligned}
 &\sup_{0\le t\le T}
  \left(\norm{\rho(t)-\bar\rho}_\X+\norm{n(t)-\bar n}_\X\right)\\
 &\qquad\le\norm{\rho_0-\bar\rho}_{L^1}
            +\norm{n_0-\bar n}_{L^1}+C_T\sqrt{\delta_0}.
 \end{aligned}
\end{equation}
Combining this with \eqref{initialestimate} proves the other estimates in
\eqref{explicitrate} and \eqref{algebraicrate}.
For the explicit
case, $\sqrt{\delta_0}\le\omega_{\rm e}(\delta_0)$ when
$\delta_0\le1$. The improved initial estimate in
Remark~\ref{rem:6.1} also proves the square-root estimate
stated for reference components bounded away from zero.

\subsection{Convergence to the fixed steady state}

Consider a sequence of weak solutions with $\delta_0^k\to0$ and the
same fixed steady state $\bar q$. The labels $\psi^k$ all start from
$\psi_0=\bar Y$. By \eqref{fluxbound}, $u^k\to0$ in
$L^2(0,T;H^1_0)$, so Lemma~\ref{lem:labelstability} gives
\begin{equation}\label{labelconvergence}
 \psi^k\to\bar Y
 \quad\text{in }L^\infty(0,T;L^r(\Om)),\qquad 1\le r<\infty.
\end{equation}

Applying Lemma~\ref{lem:explicitL1} with
$q_\circ=\qe(\psi^k(t))$ in the explicit case, and
Lemma~\ref{lem:algebraicL1} with $q_\circ=\qa(\psi^k(t))$ in the
algebraic case gives
\begin{equation}\label{movingconvergence}
 \begin{aligned}
 \norm{q^k-\qe(\psi^k)}_{L^\infty(0,T;L^1)}
 &\le C\omega_{\rm e}(\delta_0^k)\longrightarrow0
 &&\text{in the explicit case},\\
 \norm{q^k-\qa(\psi^k)}_{L^\infty(0,T;L^1)}
 &\le C\sqrt{\delta_0^k}\longrightarrow0
 &&\text{in the algebraic case}.
 \end{aligned}
\end{equation}
Note that the constants are uniform in $k$ because the bounds used in the lemmas depended only on the reference state that for any $k$ corresponds to the same constant pressure $p_0$.

To return to the prescribed steady state, recall that both maps
$q_i$, $i\in\{{\rm e},{\rm a}\}$, are $C^1$ on $[0,1]$ and
therefore Lipschitz. The reconstruction identity \eqref{bar0} and
\eqref{labelconvergence} give
\[
 \begin{aligned}
 \norm{q_i(\psi^k)-\bar q}_{L^\infty(0,T;L^1)}
 &=\norm{q_i(\psi^k)-q_i(\bar Y)}_{L^\infty(0,T;L^1)}\\
 &\le\norm{q_i'}_{L^\infty([0,1])}
      \norm{\psi^k-\bar Y}_{L^\infty(0,T;L^1)}\longrightarrow0.
 \end{aligned}
\]
Thus \eqref{movingconvergence} and the triangle inequality imply 
\begin{equation}\label{densityL1}
 q^k\to\bar q\quad\text{strongly in }
 L^\infty(0,T;L^1(\Om;\R^2)).
\end{equation}
The convergence of $u^k$, $m^ku^k$, and of the densities in
$C([0,T];\X\times\X)$ already follows from
\eqref{fluxbound}--\eqref{negativeestimate}. It remains to prove
convergence at the density energy exponents and, in the algebraic
case, convergence of the volume fraction.

\subsection{Convergence at the energy exponents}
\label{sec:energyconvergence}

The $L^1$ convergence and the uniform energy bounds give, by
interpolation, convergence of $\rho^k$ in every spatial $L^r$ with
$1\le r<\gamma$ and of $n^k$ with $1\le r<\Gamma$, uniformly in
time.  We will now use the growth of the relative energy potentials to control the high density values and to obtain the convergence in the limiting energy exponents.

In this paragraph $\J$ is $\H$ for the explicit pressure and $\F$
for the algebraic closure, and $q_\circ$ is the corresponding steady state.
The formula for $\H$ \eqref{explicitH} and the growth estimate for $\F$
in the proof of Lemma~\ref{lem:algebraicL1} give
\[
 \J(q)\ge c(\rho^\gamma+n^\Gamma),
 \qquad |D\J(q_\circ)|\le C.
\]
The second bound follows from continuity of the gradient and from the compactness of sets ${\cal K}_i$, $i\in\{{\rm e,\,a}\}$. By \eqref{Hidentity} or \eqref{Fform},
\[
 \begin{aligned}
 \J(q\mid q_\circ)
 &=\J(q)-D\J(q_\circ)\cdot q+p_0\\
 &\ge c(\rho^\gamma+n^\Gamma)-Cm.
 \end{aligned}
\]
Because $\gamma,\Gamma>1$ and at least one of $\rho,n$ is at least
$m/2$, the ratio $(\rho^\gamma+n^\Gamma)/m$ tends to infinity as
$m\to\infty$. Choose a fixed $K>2$, larger than every reference
total density, so that
\[
 \J(q\mid q_\circ)\ge c(\rho^\gamma+n^\Gamma)
 \qquad\text{for }m>K,
\]
with a possibly smaller $c>0$, uniform in $q_\circ$.
For either pressure law, we apply this estimate with $q=q^k$ and $q_\circ=q_i(\psi^k)$.
On $\{m^k>K\}$ at least one component exceeds $1$, so the
relative-energy inequality gives
\begin{equation*}
 \esssup_{0<t<T}\int_{\{m^k(t)>K\}}
       \bigl((\rho^k)^\gamma+(n^k)^\Gamma\bigr)\dd x
 \le C\delta_0^k.
\end{equation*}
Note that, on the set $\{m^k(t)>K\}$ we have
$(\rho^k)^\gamma+(n^k)^\Gamma\ge1$ and so, the above estimate can be extended to
\begin{equation}\label{tails}
 \esssup_{0<t<T}\int_{\{m^k(t)>K\}}
       \bigl((\rho^k)^\gamma+(n^k)^\Gamma+1\bigr)\dd x
 \le C\delta_0^k.
\end{equation}
Finally, due to boundedness of the reference state, on $\{m^k(t)>K\}$, we have
\begin{equation*}
   |\rho^k-\bar\rho|^\gamma+|n^k-\bar n|^\Gamma
 \le C((\rho^k)^\gamma+(n^k)^\Gamma+1),
\end{equation*}
while on  $\{m^k\le K\}$
\[
 |\rho^k-\bar\rho|^\gamma+|n^k-\bar n|^\Gamma
 \le C_K\bigl(|\rho^k-\bar\rho|+|n^k-\bar n|\bigr).
\]
Integration over the two sets, followed by \eqref{tails} and
\eqref{densityL1}, yields
\begin{equation}\label{energyconvergence}
 \begin{aligned}
 &\esssup_{0<t<T}\left(
    \norm{\rho^k(t)-\bar\rho}_{L^\gamma}^\gamma
       +\norm{n^k(t)-\bar n}_{L^\Gamma}^\Gamma\right)\\
 &\qquad\le C_K\norm{q^k-\bar q}_{L^\infty(0,T;L^1)}
              +C\delta_0^k\longrightarrow0.
 \end{aligned}
\end{equation}
This proves the remaining density assertions in
\eqref{explicitconvergence} and \eqref{algebraicconvergence}.

\subsection{The volume fraction and exact equilibrium data}
By \eqref{densityL1}, $q^k\to\bar q$ in
$L^\infty(0,T;L^1(\Om))$. We use continuity and boundedness of the
volume fraction to deduce its strong convergence, uniformly in time.
Lemma~\ref{lem:physical-gradient} and the formula
$\alpha(q)=\rho/\rho_+(p_{\rm a}(q))$ show that $\alpha$ is continuous
on $\C\setminus\{0\}$, including pure-phase states. Also
$\alpha(\bar q)=\bar\alpha$ by \eqref{bar_alpha}.

Fix $1\le r<\infty$ and $\varepsilon>0$. The reference set
$\mathcal K_{\rm a}$ is compact and separated from zero, so $\alpha$
is uniformly continuous on a compact neighbourhood of this set in
$\C$. Hence there is
$0<\delta<\operatorname{dist}(\mathcal K_{\rm a},\{0\})$, independent
of $t,x,k$, such that
\[
 |q-q_\circ|<\delta,\quad q_\circ\in\mathcal K_{\rm a},\quad q\in\C
 \quad\Longrightarrow\quad
 |\alpha(q)-\alpha(q_\circ)|<\varepsilon.
\]
For almost every $t$, we split $\Om$ according to whether or not 
$|q^k(t)-\bar q|<\delta$. On $|q^k(t)-\bar q|<\delta$ we use the preceding estimate;
on its complement we use $|\alpha^k-\bar\alpha|\le1$. This together gives
\[
 \begin{aligned}
 \int_\Om|\alpha^k(t)-\bar\alpha|^r\dd x
 &\le |\Om|\varepsilon^r
       +\bigl|\{x\in\Om:|q^k(t,x)-\bar q(x)|\ge\delta\}\bigr|\\
 &\le |\Om|\varepsilon^r
       +\frac1\delta\norm{q^k(t)-\bar q}_{L^1(\Om)}.
 \end{aligned}
\]
Taking the essential supremum in time and then letting $k\to\infty$
yields
\[
 \limsup_{k\to\infty}
 \norm{\alpha^k-\bar\alpha}_{L^\infty(0,T;L^r(\Om))}^r
 \le |\Om|\varepsilon^r.
\]
Letting $\varepsilon\to0$ proves the required convergence \eqref{alphaconvergence}.
Together with \eqref{labelconvergence}, this completes the two stability proofs. $\Box$

\medskip

\begin{remark}
  Finally, for exact equilibrium initial data, $\delta_0=0$.
Equations~\eqref{velocitybound}--\eqref{fluxbound} give $u=0$,
and \eqref{initialestimate} gives $q_0=\bar q$. The two continuity
equations then reduce to $\partial_t\rho=\partial_t n=0$, with the
prescribed initial values. Hence $q(t)=\bar q$. This also proves the
uniqueness assertion for exact equilibrium data stated in the
introduction.  
\end{remark}

\section*{Funding acknowledgements}
\noindent Alexis F. Vasseur was partially supported by the U.S. National
Science Foundation under grants DMS-2219434 and DMS-2306852.
Ewelina Zatorska was supported by the Engineering and Physical Sciences
Research Council through the Early Career Fellowship ``Nonlocal
Hydrodynamic Models of Interacting Agents'' (grant EP/V000586/1).

\section*{Declaration of generative AI use}
The authors solved the problem for additive pressure system, and then used ChatGPT to generalise the result to the algebraic pressure case. The proof generated by ChatGPT was working only for the piecewise constant reference state, and the authors came up with the strategy of how to cover arbitrary measurable reference state. The model was also used to look up the references and to write intermediate parts of the proof, and to revise the paper. The authors take sole responsibility for the correctness of the result.


\begin{thebibliography}{99}

\small
\setlength{\itemsep}{3pt}

\bibitem{BDGGH18}

D.~Bresch, B.~Desjardins, J.-M. Ghidaglia, E.~Grenier, and M.~Hillairet,
Multi-fluid models including compressible fluids,
in Y.~Giga and A.~Novotn\'y (eds.),
\emph{Handbook of Mathematical Analysis in Mechanics of Viscous Fluids},
Springer, Cham, 2018, pp.~2927--2978.
\href{https://doi.org/10.1007/978-3-319-13344-7_74}{doi:10.1007/978-3-319-13344-7\_74}.

\bibitem{BMZ19}

D.~Bresch, P.~B. Mucha, and E.~Zatorska,
Finite-energy solutions for compressible two-fluid Stokes system,
\emph{Arch. Ration. Mech. Anal.} \textbf{232} (2019), 987--1029.
\href{https://doi.org/10.1007/s00205-018-01337-6}{doi:10.1007/s00205-018-01337-6}.

\bibitem{BGV26}

C.~Burtea and D.~G\'erard-Varet,
Weak solutions of a viscous model for fluid-bubbles interaction,
\emph{Comm. Math. Phys.} \textbf{407} (2026), article 194.
\href{https://doi.org/10.1007/s00220-026-05708-z}{doi:10.1007/s00220-026-05708-z}.

\bibitem{BZjoint}

{C.~Burtea and E.~Zatorska,
The one-velocity Baer--Nunziato system as a weak limit of solutions
to a compressible two-fluid system,
preprint (2026).
\href{https://arxiv.org/abs/2611.32601v1}{arXiv:2611.32601v1}.}

\bibitem{Dafermos79}

C.~M. Dafermos,
The second law of thermodynamics and stability,
\emph{Arch. Ration. Mech. Anal.} \textbf{70} (1979), 167--179.
\href{https://doi.org/10.1007/BF00250353}{doi:10.1007/BF00250353}.

\bibitem{DiPerna79}

R.~J. DiPerna,
Uniqueness of solutions to hyperbolic conservation laws,
\emph{Indiana Univ. Math. J.} \textbf{28} (1979), 137--188.
\href{https://doi.org/10.1512/iumj.1979.28.28011}{doi:10.1512/iumj.1979.28.28011}.

\bibitem{DL}

R.~J. DiPerna and P.-L. Lions,
Ordinary differential equations, transport theory and Sobolev spaces,
\emph{Invent. Math.} \textbf{98} (1989), 511--547.
\href{https://doi.org/10.1007/BF01393835}{doi:10.1007/BF01393835}.

\bibitem{FLV26}

{C.~Faile, I.~Lacroix-Violet, and A.~F. Vasseur,
Uniqueness and stability of entropy waves among vanishing dissipation limits from the Navier--Stokes--Fourier System,
Preprint (2026).
\href{https://arxiv.org/abs/2610.14383}{arXiv:2610.14383}.}

\bibitem{FKW25}

F.~Fanelli, Y.-S. Kwon, and A.~Wr\'oblewska-Kami\'nska,
Incompressible limits at large Mach number for a reduced compressible MHD system,
Preprint (2025).
\href{https://arxiv.org/abs/2512.18078}{arXiv:2512.18078}.

\bibitem{FJN12}

{E.~Feireisl, B.~J. Jin, and A.~Novotn\'y,
Relative entropies, suitable weak solutions, and weak--strong uniqueness
for the compressible Navier--Stokes system,
\emph{J. Math. Fluid Mech.} \textbf{14} (2012), 717--730.
\href{https://doi.org/10.1007/s00021-011-0091-9}{doi:10.1007/s00021-011-0091-9}.}

\bibitem{FPP19}

E.~Feireisl, M.~Petcu, and D.~Pra\v z\'ak,
Relative energy approach to a diffuse interface model of a compressible two-phase flow,
\emph{Math. Methods Appl. Sci.} \textbf{42} (2019), 1465--1479.
\href{https://doi.org/10.1002/mma.5436}{doi:10.1002/mma.5436}.

\bibitem{FH20}

J.~Fischer and S.~Hensel,
Weak--strong uniqueness for the Navier--Stokes equation for two fluids with surface tension,
\emph{Arch. Ration. Mech. Anal.} \textbf{236} (2020), 967--1087.
\href{https://doi.org/10.1007/s00205-019-01486-2}{doi:10.1007/s00205-019-01486-2}.

\bibitem{JKNN21}

B.~Jin, Y.-S. Kwon, \v S. Ne\v casov\'a, and A.~Novotn\'y,
Existence and stability of dissipative turbulent solutions to a simple bi-fluid model of compressible fluids,
\emph{J. Elliptic Parabol. Equ.} \textbf{7} (2021), 537--570.
\href{https://doi.org/10.1007/s41808-021-00137-6}{doi:10.1007/s41808-021-00137-6}.

\bibitem{JN19}

B.~J. Jin and A.~Novotn\'y,
Weak-strong uniqueness for a bi-fluid model for a mixture of non-interacting compressible fluids,
\emph{J. Differential Equations} \textbf{268} (2019), 204--238.
\href{https://doi.org/10.1016/j.jde.2019.08.025}{doi:10.1016/j.jde.2019.08.025}.

\bibitem{KV16}

M.-J. Kang and A.~Vasseur,
Criteria on contractions for entropic discontinuities of systems of conservation laws,
\emph{Arch. Ration. Mech. Anal.} \textbf{222} (2016), 343--391.
\href{https://doi.org/10.1007/s00205-016-1003-1}{doi:10.1007/s00205-016-1003-1}.

\bibitem{KVW}

M.-J. Kang, A.~F. Vasseur, and Y.~Wang,
Uniqueness of a planar contact discontinuity for 3D compressible Euler system in a class of zero dissipation limits from Navier--Stokes--Fourier system,
\emph{Comm. Math. Phys.} \textbf{384} (2021), 1751--1782.
\href{https://doi.org/10.1007/s00220-021-04100-3}{doi:10.1007/s00220-021-04100-3}.

\bibitem{KVW25}

{M.-J. Kang, A.~F. Vasseur, and Y.~Wang,
Time-asymptotic stability of generic Riemann solutions for compressible Navier--Stokes--Fourier equations,
\emph{Arch. Ration. Mech. Anal.} \textbf{249} (2025), article 42.
\href{https://doi.org/10.1007/s00205-025-02116-w}{doi:10.1007/s00205-025-02116-w}.
\href{https://arxiv.org/abs/2306.05604}{arXiv:2306.05604}.}

\bibitem{Lebot26}

C.~Lebot,
Low-Mach-number limit of a compressible two-phase flow system with algebraic closure,
Preprint (2026).
\href{https://arxiv.org/abs/2602.23189v3}{arXiv:2602.23189v3}.

\bibitem{LV11}

N.~L\'eger and A.~Vasseur,
Relative entropy and the stability of shocks and contact discontinuities for systems of conservation laws with non-BV perturbations,
\emph{Arch. Ration. Mech. Anal.} \textbf{201} (2011), 271--302.
\href{https://doi.org/10.1007/s00205-011-0431-1}{doi:10.1007/s00205-011-0431-1}.

\bibitem{LLMPZ}

{Y.~Li, M.~Luk\'a\v cov\'a-Medvid'ov\'a, M.~Pokorn\'y, and E.~Zatorska,
Weak-strong uniqueness for bi-fluid compressible system with algebraic closure,
Preprint (2026).
\href{https://arxiv.org/abs/2602.15970v2}{arXiv:2602.15970v2}.}

\bibitem{LiShe22}

Y.~Li and B.~She,
A numerical approach for the existence of dissipative weak solutions to a compressible two-fluid model,
\emph{J. Math. Fluid Mech.} \textbf{24} (2022), article 78.
\href{https://doi.org/10.1007/s00021-022-00706-2}{doi:10.1007/s00021-022-00706-2}.

\bibitem{LS19}

Y.~Li and Y.~Sun,
Global weak solutions to a two-dimensional compressible MHD equations of viscous non-resistive fluids,
\emph{J. Differential Equations} \textbf{267} (2019), 3827--3851.
\href{https://doi.org/10.1016/j.jde.2019.04.024}{doi:10.1016/j.jde.2019.04.024}.

\bibitem{LZ21}

Y.~Li and E.~Zatorska,
Remarks on weak--strong uniqueness for two-fluid model,
in M.~Milman, J.~Xiao, and B.~Zegarlinski (eds.),
\emph{Geometric Potential Analysis}, De Gruyter, Berlin/Boston, 2022, pp.~281--290.
\href{https://doi.org/10.1515/9783110741711-016}{doi:10.1515/9783110741711-016}.

\bibitem{MMMNPZ16}

D.~Maltese, M.~Mich\'alek, P.~B. Mucha, A.~Novotn\'y, M.~Pokorn\'y,
and E.~Zatorska,
Existence of weak solutions for compressible Navier--Stokes equations
with entropy transport,
\emph{J. Differential Equations} \textbf{261} (2016), 4448--4485.
\href{https://doi.org/10.1016/j.jde.2016.06.029}{doi:10.1016/j.jde.2016.06.029}.

\bibitem{Novotny20}

{A.~Novotn\'y,
Weak solutions for a bi-fluid model for a mixture of two compressible non interacting fluids,
\emph{Sci. China Math.} \textbf{63} (2020), 2399--2414.
\href{https://doi.org/10.1007/s11425-019-9552-1}{doi:10.1007/s11425-019-9552-1}.}

\bibitem{NP}

A.~Novotn\'y and M.~Pokorn\'y,
Weak solutions for some compressible multicomponent fluid models,
\emph{Arch. Ration. Mech. Anal.} \textbf{235} (2020), 355--403.
\href{https://doi.org/10.1007/s00205-019-01424-2}{doi:10.1007/s00205-019-01424-2}.

\bibitem{V16}

A.~Vasseur,
Relative entropy and contraction for extremal shocks of conservation laws up to a shift,
in \emph{Recent Advances in Partial Differential Equations and Applications},
\emph{Contemp. Math.} \textbf{666} (2016), 385--404.
\href{https://doi.org/10.1090/conm/666/13296}{doi:10.1090/conm/666/13296}.

\bibitem{VW15}

A.~Vasseur and Y.~Wang,
The inviscid limit to a contact discontinuity for the compressible Navier--Stokes--Fourier system using the relative entropy method,
\emph{SIAM J. Math. Anal.} \textbf{47} (2015), 4350--4359.
\href{https://doi.org/10.1137/15M1023439}{doi:10.1137/15M1023439}.

\bibitem{VWY}

A.~Vasseur, H.~Wen, and C.~Yu,
Global weak solution to the viscous two-fluid model with finite energy,
\emph{J. Math. Pures Appl.} \textbf{125} (2019), 247--282.
\href{https://doi.org/10.1016/j.matpur.2018.06.019}{doi:10.1016/j.matpur.2018.06.019}.

\bibitem{Wen}

H.~Wen,
On global solutions to a viscous compressible two-fluid model with unconstrained transition to single-phase flow in three dimensions,
\emph{Calc. Var. Partial Differential Equations} \textbf{60} (2021), article 158.
\href{https://doi.org/10.1007/s00526-021-02032-3}{doi:10.1007/s00526-021-02032-3}.

\end{thebibliography}
\end{document}